\documentclass[11pt,reqno,letterpaper]{amsart}
\usepackage[T1]{fontenc}
\usepackage{amsmath,amssymb,mathtools,enumitem,needspace}
\usepackage{hyperref}
\allowdisplaybreaks[3]
\makeatletter
\def\th@plain{
	\thm@notefont{}
	\itshape
}
\def\th@definition{
	\thm@notefont{}
	\normalfont
}
\makeatother

\usepackage{xcolor}
\theoremstyle{plain}
\newtheorem{theorem}{Theorem}[section]
\newtheorem*{theorem*}{Theorem}
\numberwithin{equation}{section}
\newtheorem{mainthm}{Theorem}

\newtheorem{lemma}[theorem]{Lemma}
\newtheorem{prop}[theorem]{Proposition}

\theoremstyle{definition}

\newtheorem{rem}[theorem]{Remark}

\theoremstyle{remark}

\newtheorem*{claim}{Claim}

\numberwithin{theorem}{section}
\numberwithin{table}{section}
\numberwithin{figure}{section}

\renewcommand{\le}{\leqslant}
\renewcommand{\leq}{\leqslant}
\renewcommand{\ge}{\geqslant}
\renewcommand{\geq}{\geqslant}

\newcommand{\C}{\mathbb{C}}
\newcommand{\R}{\mathbb{R}}
\newcommand{\Q}{\mathbb{Q}}
\newcommand{\N}{\mathbb{N}}
\newcommand{\D}{\mathbb{D}}

\newcommand{\I}{\mathbf{i}}
\providecommand{\abs}[1]{\lvert#1\rvert}
\providecommand{\Absbig}[1]{\bigl\lvert#1\bigr\rvert}
\providecommand{\AbsBig}[1]{\Bigl\lvert#1\Bigr\rvert}
\providecommand{\Absbigg}[1]{\biggl\lvert#1\biggr\rvert}

\providecommand{\norm}[1]{\lVert#1\rVert}
\providecommand{\Normbig}[1]{\bigl\lVert#1\bigr\rVert}

\providecommand{\Normbigg}[1]{\biggl\lVert#1\biggr\rVert}

\renewcommand{\:}{\colon}
\renewcommand{\=}{\coloneqq}
\newcommand{\dd}{\,\mathrm{d}}
\newcommand{\bigO}{\mathcal{O}}
\providecommand{\MR}{\relax\ifhmode\unskip\space\fi MR }
\setlist[enumerate,1]{label=\textup{(\roman*)},ref=\roman*,itemsep=4pt}
\hypersetup{
	pdftitle={Computability and Complexity in Value Distribution Theory},
	pdfauthor={Qiandu~He, Zhiqiang~Li, Chengliang~Tan, Michael~Yampolsky},
	colorlinks=false,
	pdfborder={0 0 1},
	linktoc=all,
	linkbordercolor={0 1 0},
	citebordercolor={1 0 0},
	urlbordercolor={0 0 1}
}

\begin{document}
	\title[Computability and Complexity in Value Distribution Theory]{Computability and Complexity \\in Value Distribution Theory}
	\makeatletter
	\renewcommand{\@setauthors}{\begingroup
		\trivlist
		\centering\normalsize \@topsep30\p@\relax
		\advance\@topsep by -\baselineskip
		\item\relax
		\authors
		\vspace{14pt}
		\endtrivlist
		\endgroup
	}
	\makeatother
	\author[Qiandu~He, Zhiqiang~Li, Chengliang~Tan, and Michael~Yampolsky]{
		\resizebox{\textwidth}{!}{
			\begin{tabular}{c}Qiandu~He\\[-3pt]\Small Peking University  \end{tabular}\;
			\begin{tabular}{c}Zhiqiang~Li\\[-3pt]\Small Peking University  \end{tabular}\;
			\begin{tabular}{c}Chengliang~Tan\\[-3pt]\Small Peking University  \end{tabular}\;
			\begin{tabular}{c}Michael~Yampolsky\\[-3pt]\Small University of Toronto  \end{tabular}
		}
	}
	\subjclass[2020]{Primary 03D78, 30D35; Secondary 30D20, 30J10}
	\keywords{Computable analysis, value distribution, computational complexity, entire functions, Blaschke products}
	\date{}
	
	\begin{abstract}
		We construct polynomial-time computable entire functions with non-computable order, zero exponent of convergence,  finite limit on the positive real axis, or deficiency at zero. We obtain similar results for computable Blaschke products, constructing examples with prescribed non-computable values of boundary zero exponent and the logarithmic order of the derivative. From the latter, we also derive a construction of a computable meromorphic function with infinitely many poles and a prescribed non-computable order in the plane.
	\end{abstract}
	\maketitle

	\section{Introduction}
	Questions of computability and computational complexity have become increasingly central to the study of analytic objects. 
	This is largely explained by analytic experimentation and numerical simulation of analytic quantities -- important both in gaining theoretical insight and in practical applications. 
	With the rise of AI and formal verification of analytic proofs, it is valuable to understand which analytic definitions hide within them computational intractability. 
	A concise formal definition of an analytic quantity does not by itself guarantee that it will be straightforward to compute. 
	This paper presents new examples of this phenomenon in the classical and beautiful theory of growth and value distribution of analytic functions.
	
	Value distribution theory was established systematically by Rolf Nevanlinna in 1925 \cite{Nevanlinna1925}. It has since become one of the cornerstones of modern complex analysis, with important applications to complex differential and difference equations, transcendental dynamics, and the study of holomorphic curves in complex geometry.  The growth and value distribution of an analytic function are generally described by limits at infinity or at the boundary. We ask how much computational information can be lost in passing from the function to these asymptotic quantities.
	
	For instance, for an entire function $f$, the order $\rho(f)$ is defined as
	\begin{equation}
		\label{eq:entire-order}
		\rho(f)\=\underset{r\to +\infty}{\lim\sup}\frac{{\log^+}{\log^+}M(r,f)}{\log r},
	\end{equation}
	where $M(r,f)\=\max\{\abs{f(z)}:\abs{z}=r\}$ for $r>0$. We ask whether $\rho(f)$ can be effectively computed for a computable function $f$ -- and answer in the negative even when the function can be approximated on every compact set in polynomial time. We obtain the same results for the exponent of convergence of zeros $\lambda_Z(f)$, a finite limit along the positive real axis, and the Nevanlinna deficiency $\delta(0,f)$.
	
	More strongly, any prescribed computable time bound can be exceeded infinitely often by every algorithm computing one of these quantities, while the function itself remains polynomial-time computable.
	
	In the same spirit, we consider infinite Blaschke products $B$ in the unit disk. Here the analogous quantity to \eqref{eq:entire-order} is the logarithmic growth order of the derivative, $\rho_{\log}(B')$. We obtain similar results for it as well as for the exponent of convergence of zeros to the unit circle $\lambda_\partial(B)$. Via the Cayley transform, these results translate into statements about non-computable orders of computable meromorphic functions with infinitely many poles.
	
	The proofs employ a common mechanism. We start with a convergent computable sequence which encodes the desired quantity, but need not have a computable modulus of convergence. We place its successive terms into a ``lacunary'' analytic series or product at increasingly distant scales. Explicit tail estimates make the resulting function computable on compact sets without revealing how fast the encoded sequence converges.
	
	This distinction between effective local information and limiting invariants also occurs in complex dynamics: computable coefficients need not yield computable Julia sets, and computable Julia sets can have arbitrarily high complexity \cite{BravermanYampolsky2006,BY09,RojasYampolsky2021}. In \cite{YS25}, a computable infinite series given by a Brjuno-like function can have a non-computable sum.
	
	The computable analysis of analytic functions goes back to Pour-El and Caldwell \cite{PMC75}. More recent work studies the information carried by representations of analytic functions \cite{PaulySteinberg2018} and the role of analytic bounds in numerical complexity \cite{KawamuraMullerRosnickZiegler2015}. For bounded analytic functions, Matheson and McNicholl \cite{MCN08} proved that computable Blaschke products have computable zero sequences, whereas the converse can fail. McNicholl \cite{McNichollInner2008} identified the additional information supplied by the Blaschke sum. Our constructions retain effective local convergence while making asymptotic growth quantities non-computable.
	
	\medskip
	\noindent{\bf Acknowledgments.} 
	Q.~H., Z.~L., and C.~T.\ were partially supported by Beijing Natural Science Foundation (JQ25001) and National Natural Science Foundation of China (12471083). M.~Y.\ was partially supported by NSERC Discovery grant.
	
	\Needspace{5\baselineskip}
	\medskip
	\noindent\textbf{AI disclosure.}
	The authors established the main results and developed their proofs. AI tools assisted the authors in checking the proofs and refining the language of the manuscript. The authors take full responsibility for the content of this article.

	\section{Analytic notions and computational conventions}
	\label{sec:preliminaries}
	
	\subsection{Growth and value distribution}
	We use the standard notation of \cite{Ha64,GAOI08,Levin1996}. 
	Set $\N\= \{1,\,2,\,\ldots\}$ and $\N_0\=\{0\}\cup\N$. 
	
	Let $f$ be a meromorphic function on $\C$, and $n(r,f)$ count its poles in $\{z\in\C:\abs{z}\leq r\}$, with multiplicity, for each $r\geq 0$. For each $r>0$, define
	\begin{equation*}
	N(r,f)\=\int_0^r \!\frac{n(t,f)-n(0,f)}{t}\dd t
	+n(0,f)\log r.
	\end{equation*}
	Equivalently,
	\begin{equation}\label{eq:eqdefofN}
	N(r,f)=\sum_{0<\abs{a_j}<r}\log\frac{r}{\abs{a_j}}+n(0,f)\log r,
	\end{equation}
	where the nonzero poles $a_j$ of $f$ are repeated according
	to multiplicity. Indeed, each listed pole $a_j$ with
	$\abs{a_j}<r$ contributes
	$\int_{\abs{a_j}}^{r} \! \frac{\mathrm{d} t}{t}=\log(r/\abs{a_j})$ to the integral,
	while poles on $\abs{z}=r$ contribute zero.
	
	The \emph{proximity function} is 
	\begin{equation*}
		m(r,f)\=\frac1{2\pi}\int_0^{2\pi}\!\log^+\Absbig{f\bigl(re^{\I\theta}\bigr)}\dd\theta,
	\end{equation*}
	where ${\log^+}x\=\max\{\log x,\,0\}$ for $x>0$ and ${\log^+}0\=0$. The \emph{characteristic} is defined by $T(r,f)\=m(r,f)+N(r,f)$.
	The \emph{order} of the meromorphic function $f$ is
	\begin{equation}
		\rho(f)\=\limsup_{r\to+\infty}\frac{{\log^+}T(r,f)}{\log r}.\label{eq:equivalentdefofrho}
	\end{equation}
	
	If $g$ is an entire function on $\C$, we have $T(r,g)=m(r,g)$ for each $r>0$. With $M(r,g)=\max\{\abs{g(z)}:\abs{z}=r\}$, the comparison
	\begin{equation*}
		T(r,g)\leq{{\log^+}M(r,g)}\leq\frac{R+r}{R-r}T(R,g),
		\quad 0<r<R,
	\end{equation*}
	shows that the definition of order in \eqref{eq:equivalentdefofrho} agrees with that in \eqref{eq:entire-order} for entire functions. An entire function $f$ is said to be of \emph{exponential type} if $\log^+ M(r,f)=\bigO(r)$ as $r\to+\infty$.
	
	Let $f$ be a meromorphic function on $\C$ with $f\not\equiv0$. 
	Its \emph{zero exponent of convergence} is defined by
	\begin{equation}
		\lambda_Z(f)
		\=\inf\Bigl\{s>0:\sum\nolimits_{j}\abs{z_j}^{-s}<+\infty\Bigr\},\label{eq:defofzeroexponent}
	\end{equation} 
	where the sum ranges over all nonzero zeros $z_j$ of $f$, counted with multiplicity.

	For $a\in\C$ and a nonconstant meromorphic $f$ on $\C$, the \emph{deficiency} at $a$ is
	\begin{equation*}
		\delta(a,f)\=1-\limsup_{r\to+\infty}\frac{N(r,1/(f-a))}{T(r,f)}.
	\end{equation*}
	We only prescribe the deficiency at zero in this paper, which requires control of both the distribution of zeros and the growth of the function.
	
	Let $f(z)$ be a meromorphic function, $C$ a continuous curve in $\C$ given by an equation $z=z(t)$, $0\leq t<+\infty$, and $\abs{z(t)}\to+\infty$ as $t\to+\infty$. If there exists an $a\in\C\cup\{\infty\}$ such that
	\begin{equation*}
		\lim_{z\to\infty,\,z\in C}f(z)=\lim_{t\to+\infty}f(z(t))=a,
	\end{equation*}
	then $a$ is called an \emph{asymptotic value} of the function $f(z)$, and $C$ is called an \emph{asymptotic curve}. In this paper, the finite asymptotic values along the positive real axis are considered, that is, limits of the form $\lim_{x\to+\infty}f(x)$.
	
	For a nonzero $a\in\D$, we write $b_a(z)\=\frac{\abs{a}}{a}\frac{a-z}{1-\overline{a}z},\,z\in\D$, for the \emph{normalized Blaschke factor}. 
	For $m\in\N_0$, $\zeta\in\C$ with $\abs{\zeta}=1$, and a complex sequence $\{a_j\}_{j\in\N}$ in $\D\smallsetminus \{0\}$ with $\sum_{j=1}^{+\infty}(1-\abs{a_j})<+\infty$, define an \emph{infinite Blaschke product} of the form
	\begin{equation*}
		B(z)\=\zeta z^m\prod_{j=1}^{+\infty}b_{a_j}(z),\quad z\in\D.
	\end{equation*}
	This product converges locally uniformly and $\abs{B(z)}\leq1$ for each $z\in\D$. 
	The \emph{boundary zero exponent} of $B$ is
	\begin{equation*}
		\lambda_\partial(B)\=\inf\biggl\{s>0:\sum_{j=1}^{+\infty}(1-\abs{a_j})^s<+\infty\biggr\}.
	\end{equation*}
	
	We also use the same characteristic notation $m(r, f)$, $N(r, f)$, and $T(r, f)$ for a meromorphic function $f$ on $\D$, where $0<r<1$. Its \emph{logarithmic order} is defined by
	\begin{equation*}
		\rho_{\log}(f)\=\limsup_{r\uparrow1}\frac{\log\max\{1,\,T(r,f)\}}{\log t(r)},
	\end{equation*}
	where $t(r)\=\log(1/(1-r))$ \cite{HeittokangasWen2014}. Cauchy's estimate gives $T(r,B')\leq t(r)+\log2$, so $\rho_{\log}(B')\leq1$. Standard inequalities for sums, products, and reciprocals, allowing additive constants independent of $r$, will be used in both $\C$ and $\D$ \cite{Ha64}.
	
	\subsection{Computability and complexity}
	For a detailed introduction to the notions of computable analysis, see~e.g.~\cite{Wei00,Tutor}. 
	The notion of an \emph{algorithm} is usually formalized as a \emph{Turing machine} (TM) introduced by Turing in his seminal paper \cite{Tur37}. 
	The computational power of a TM is provably equivalent to that of a script in any modern programming language under unlimited computational resources.
	
	Integer data are encoded in binary form. 
	A rational number is encoded by a pair $(p,q)\in\mathbb Z\times\N$ representing $p/q$.
	A complex rational is encoded by the rational encodings of its real and imaginary parts.
	In this paper, running time is measured in Turing-machine steps, including those needed to write the output.
	
	A sequence $\{q_j\}_{j\in\N}$ in $\Q$ (resp.\ $\Q(\I)$) is \emph{computable} if there exists an algorithm which, on input $j\in\N$, outputs $q_j$. 
	Furthermore, we call the sequence $\{q_j\}_{j\in\N}$ \emph{polynomial-time computable} if such an algorithm can be chosen to output $q_j$ in time polynomial in $j$ for all $j\in\N$. 
	
	A real (resp.\ complex) number $x$ is \emph{computable}
	if a single algorithm, on each input $n\in\N$, outputs
	$q_n\in\Q$ (resp.\ $q_n\in\Q(\I)$) satisfying
	$\abs{x-q_n}<2^{-n}$.
	For a computable nondecreasing function $\mathsf T\colon\N\to\N$, we say that a computable real (resp.\ complex) $x$ has
	\emph{time complexity bounded below by $\mathsf T$}
	if every such algorithm for $x$ has running time greater than $\mathsf T(n)$ for infinitely many precisions $n$.
	A real is \emph{lower semicomputable} (resp.\ \emph{upper semicomputable}) if it is the limit of a computable nondecreasing (resp.\ nonincreasing) rational sequence.
    A complex number is \emph{limit computable} if it is the limit of a computable sequence in $\Q(\I)$, with no prescribed convergence rate. 
	
	It should be noted that a computable convergent sequence need not have a computable limit. The following classical example which is derived from the \emph{Halting Problem} shows this phenomenon even for monotone sequences. 
	For related examples, see ~\cite{Tur37}.
	
	\begin{prop}\label{prop:noncomputable-limit}
		There exists a computable nondecreasing rational sequence converging to a non-computable real number.
	\end{prop}
	
	\begin{proof}
		Let $\{M_n\}_{n\in\N}$ be an effective enumeration of all Turing machines. For each $n\in\N$, define $p(n)\=1$ if $M_n$ halts on empty input and $p(n)\=0$ otherwise. 
		
		Set $\omega\=\sum_{n=1}^{+\infty}3^{-n}p(n)$. A machine computing $\omega$ could be used to solve the Halting Problem and thus cannot exist. Hence, $\omega$ is non-computable.
		For $j\in\N$, put
		\begin{equation*}
		\omega_j\=\sum_{n=1}^{j}\frac{k_j(n)}{3^n},
		\quad\text{ where }
		k_j(n)\=
		\begin{cases}
			1 & \text{ if $M_n$ halts within $j$ steps},\\
			0 & \text{ otherwise}.
		\end{cases}
		\end{equation*}
		The rational sequence $\{\omega_j\}_{j\in\N}$ is clearly computable by emulating the first $j$ programs in the enumeration $\{M_n\}_{n\in\N}$ for $j$ steps. On the other hand, $\{\omega_j\}_{j\in\N}$ is nondecreasing and converges to $\omega$ as $j\to+\infty$.
	\end{proof}
	
	We now turn to the computability of analytic functions. For $r>0$ and a function $h$ continuous on $\{z\in\C:\abs{z}\leq r\}$, put $\norm{h}_r \=\sup\{\abs{h(z)}:\abs{z}\leq r\}$. Polynomials in $\Q(\I)[z]$ are represented by their complete coefficient lists in increasing order of degree, including zero coefficients.
	
	For an entire function $f\colon\C\to\C$, we say that $f$ is \emph{computable} if there exists an algorithm which on input $R\in\N$ and $n\in\N$, outputs $P_{R,n}(z)\in \Q(\I)[z]$ with $\norm{f-P_{R,n}}_R<2^{-n}$. Furthermore, we call $f$ \emph{polynomial-time computable} if such an algorithm can be chosen to output $P_{R,n}$ in time polynomial in $R+n$ for all $R\in\N$ and $n\in\N$. 
	For an analytic function $g\colon\D\to\C$, we say that $g$ is \emph{computable} if there exists an algorithm which on input $m\in\N$ and $n\in\N$, outputs $Q_{m,n}(z)\in \Q(\I)[z]$ with $\norm{g-Q_{m,n}}_{r_m}<2^{-n}$, where $r_m\=1-2^{-m}$. 
	See \cite{PaulySteinberg2018} for related representation questions.

        An \emph{oracle} is a subset $X\subseteq\mathbb N$. A Turing machine $M^X$
with oracle $X$ may query whether a given $n\in\mathbb N$ belongs to
$X$ and receive the correct answer in one computational step.

If $x\in (0,1]$ is given by
\begin{equation*}
    x=\sum_{n=1}^{+\infty} b_n2^{-n}\text{ with }b_n\in\{0,\,1\},
\end{equation*}
  then the set $X=\{n\in\N:b_n=1\}$ can be used to encode $x$. Agreeing on a similar encoding by a subset $X\subseteq\mathbb N$  for any real or complex number $x$, we can say that $X$ is an \emph{oracle for }$x$.
  
Equivalently, recall that
a \emph{Cauchy name} for a real or complex number $x$ is a function
$\varphi:\N\to \Q$ or $\Q(\mathbf{i})$ respectively,
such that $\abs{\varphi(n)-x}<2^{-n}$ for every $n\in\N$.
Then an oracle for $x$ is a Cauchy name $\varphi$ of $x$ with bit length of $\varphi(n)$ equal to $\bigO(n)$.
An algorithm can use this oracle by querying an index $n$ and receiving $\varphi(n)$ at the computational cost $\bigO(n)$.

	In this paper, we regard a meromorphic function on $\C$ as a map into $\widehat{\C}$. Moreover, we denote the chordal metric on $\widehat{\C}$ by $\chi$.
	A meromorphic function $f$ on $\C$ is called \emph{computable} if there exists an algorithm which for each $n\in\N$ and $x\in\C$, on input $n$ and with access to an oracle $\varphi$ of $x$,
outputs $p_n\in\Q(\mathbf{i})\cup\{\infty\}$ with
$\chi(p_n,f(x))<2^{-n}$.

	A construction from computable data is \emph{uniform}
	if a single algorithm, given programs computing admissible input data and the specified rational bounds, outputs a program computing the required object.
	For the constructions in Theorem~A, the output program has running time polynomial in $R+n$, where the polynomial may depend on the supplied input program and rational bounds.
	
	\section{Statements of the main results}
	\label{sec:statements}
	
	\begin{mainthm}
		\label{thm:entire} 
		\begin{enumerate}
			\item Let $0<a<b<+\infty$ be rational. From any computable convergent sequence $\{u_j\}_{j\in\N_0}$ in $\Q\cap[a,b]$, with limit $\alpha$, one can construct a polynomial-time computable entire function $P$ such that
			\begin{equation*}
				\rho(P)=\lambda_Z(P)=\alpha,
			\end{equation*}
			and in fact, $\log T(r,P)/\log r\to\alpha$ as $r\to+\infty$.
			\item From any computable convergent sequence $\{u_j\}_{j\in\N_0}$ in $\Q(\I)$, with limit $A$, and a bound $B\in\Q_{>0}$
			satisfying $\sup\{\abs{u_j} : j\in \N_0\}\leq B$, one can construct a polynomial-time computable entire function $H$
			with
			\begin{equation*}
				\lim_{x\to+\infty}H(x)=A.
			\end{equation*}
			\item Let $0<a<b<1$ be rational. From any nonincreasing computable sequence $\{u_j\}_{j\in\N_0}$ in $\Q\cap[a,b]$ with
			limit $\alpha$, one can construct a polynomial-time computable entire function $G$ of exponential
			type and order one such that
			\begin{equation*}
				\delta(0,G)=\alpha.
			\end{equation*}
		\end{enumerate}
        All of the above constructions are uniform.
	\end{mainthm}
	
	Note that any of the limiting quantities in the theorem can be non-computable -- thus a computable entire function can have a non-computable order, etc. We next address whether non-computable growth invariants can be produced with functions which are ``easy'' to compute -- that is, have polynomial
	time complexity.
	
	\begin{mainthm}
		\label{thm:complexity}
		Let $\mathcal I(f)$ be any one of $\rho(f)$, $\lambda_Z(f)$, $\lim_{x\to+\infty}f(x)$, and $\delta(0,f)$.
		\begin{enumerate}
			\item There is a polynomial-time computable entire function $f$ for which $\mathcal I(f)$
			exists and is non-computable.
			\item For each computable nondecreasing function $\mathsf T\:\N\to\N$, there is a polynomial-time computable entire function $f$ for which $\mathcal I(f)$ has time complexity bounded below by $\mathsf T$.
		\end{enumerate}
	\end{mainthm}
	
	Next, we turn our attention to infinite Blaschke products and ask whether the distribution of zeros and the growth of the derivative can be prescribed independently.
	
	\begin{mainthm}
		\label{thm:blaschke}
		Let $\tfrac12\leq a_-\leq a_+<1$ and $0<b_-\leq b_+<1$ be rational. From any computable convergent sequences $\{\alpha_j\}_{j\in\N}$ in $\Q\cap[a_-, a_+]$ and $\{\beta_j\}_{j\in\N}$ in $\Q\cap [b_-, b_+]$, with limits $\alpha$ and $\beta$, respectively, one can construct a computable Blaschke product $B$ such that
		\begin{equation*}
			\lambda_\partial(B)=\alpha \quad \text{ and }\quad
			\lim_{r\uparrow1}\frac{\log T(r,B')}{\log t(r)}=\beta.
		\end{equation*}
		In particular, $\rho_{\log}(B')=\beta$. The construction is uniform.
	\end{mainthm}
	
	The Blaschke product constructed in Theorem~\ref{thm:blaschke} has two components. One of them controls $\lambda_\partial(B)$ and contributes only bounded characteristic of the derivative. Another component controls the growth of $B'$ and has boundary exponent $1/2$. The endpoint $1/2$ is sharp: if $\lambda_\partial(B)<1/2$, then $T(r,B')$ is bounded (Proposition~\ref{prop:threshold}). The theorem therefore allows two independent non-computable quantities even when both $B$ and $B'$ are computable on compact disks.
	
	From the statement for Blaschke products we then derive:
	\begin{mainthm}
		\label{thm:meromorphic}
		Let $0<a\leq b<1$ be rational. From any computable sequence $\{\alpha_j\}_{j\in\N}$ in $\Q\cap[a,b]$ with limit $\alpha$, one can construct a computable meromorphic function $F$ on $\C$, with infinitely many poles, such that
		\begin{equation*}
			\lim_{R\to+\infty}\frac{\log T(R,F)}{\log R}=\alpha.
		\end{equation*}
		Its restriction to the right half-plane is $C\circ\psi$, where $C$ is a computable Blaschke product and $\psi(w)\=(w-1)/(w+1)$ is the Cayley transform. The construction is uniform.
	\end{mainthm}
	
	\begin{rem}
		\label{rem:arbitrary-meromorphic-order}
		The order-realization conclusion of Theorem~\ref{thm:meromorphic} extends to every rational interval $[a,b]\subseteq(0,+\infty)$. From a computable sequence $\{\alpha_j\}_{j\in\N}$ in $\Q\cap[a,b]$ converging to $\alpha$, one can uniformly construct a computable meromorphic function $G$ on $\C$, with infinitely many poles, such that
		\begin{equation*}
			\lim_{R\to+\infty}\frac{\log T(R,G)}{\log R}=\alpha.
		\end{equation*}
		The idea is to choose an integer $q>b$, apply Theorem~\ref{thm:meromorphic} to the sequence $\alpha_j/q$, and set $G(z)\=F_0(z^q)$ for the resulting function $F_0$. Composition preserves computability, and the identity $T(R,G)=T(R^q,F_0)$ gives the prescribed growth.
	\end{rem}
	
	Choosing non-computable limits in Theorems~\ref{thm:blaschke} and~\ref{thm:meromorphic} gives computable Blaschke products $B$ with non-computable $\lambda_\partial(B)$ and $\rho_{\log}(B')$, and computable meromorphic functions of non-computable order.

  \subsection{Relativization and higher Turing degrees}
  \label{sec:relativization}
All of our results can be strengthened by giving the Turing machines access to an oracle. We chose not to include the overly technical statements in the proofs to keep the paper accessible to analysts. For completeness, we give a brief outline below. We will say that a computation is carried out \emph{relative to an oracle }$X$ if it is carried out by $M^X$.

For sets $X,\,Y\subseteq\mathbb N$, $Y$ is \emph{Turing reducible} to $X$, denoted by $Y\leq_T X$, if membership in $Y$ can be decided by a Turing machine $M^X$ with oracle $X$.
Mutual reducibility defines an equivalence relation; the equivalence class of $X$ is its \emph{Turing degree}, denoted by $\deg_T(X)$. The \emph{Turing jump} of $X$ is the relative halting problem
\begin{equation*}
  X'=\bigl\{e\in\N:M_e^X(e)\text{ halts}\bigr\},
\end{equation*}
where $\{M_e\}_{e\in\N}$ is an effective enumeration of oracle Turing machines. It satisfies $X<_T X'$.
For a real number $x$, its Turing degree is the degree of its lower cut $\{q\in\mathbb Q:q<x\}$ under a fixed computable coding of
$\mathbb Q$. For a complex number, its Turing degree is the join of the Turing degrees of its real and imaginary parts.

A number is \emph{limit computable relative to $X$} if it is the limit of an $X$-computable sequence in $\mathbb Q$ or $\mathbb Q(\I)$, without a prescribed convergence rate. By the relativized Shoenfield limit lemma (see \cite[Theorem~2.18 and Corollary~5.6]{Brattka2018}), these are precisely the numbers computable relative to $X'$. A real number is \emph{upper semicomputable relative to $X$} if the approximating sequence can be chosen nonincreasing. Polynomial time relative to $X$ is measured in the usual oracle-machine model: oracle answers cost one step, and the time needed to write queries is counted.

\medskip
\noindent\textbf{Relativized statements.}
Theorems A--D hold with all computations performed relative to any fixed oracle $X$. In particular, the following hold:
\begin{enumerate}
  \item[(i)] For every positive $X'$-computable real $\alpha$, there is an entire function $P$, polynomial-time computable relative to $X$, such that
  \begin{equation*}
    \rho(P)=\lambda_Z(P)=\alpha,
  \end{equation*}
  and in fact, $\log T(r,P)/\log r\to\alpha$ as $r\to+\infty$.

  \item[(ii)] For every $X'$-computable complex number $A$, there is an entire function $H$, polynomial-time computable relative to $X$, with
  \begin{equation*}
    \lim_{x\to+\infty}H(x)=A.
  \end{equation*}
  Conversely, every finite positive-ray limit of an $X$-computable entire function is $X'$-computable.

  \item[(iii)] For every $\alpha\in(0,1)$ that is upper semicomputable relative to $X$, there is an entire function $G$ of exponential type and order one, polynomial-time computable relative to $X$, such that
  \begin{equation*}
    \delta(0,G)=\alpha.
  \end{equation*}

  \item[(iv)] For independently prescribed $X'$-computable reals $\alpha\in[1/2,1)$ and $\beta\in(0,1)$, there is an $X$-computable Blaschke product $B$ such that
  \begin{equation*}
    \lambda_\partial(B)=\alpha \quad \text{ and }\quad
    \lim_{r\uparrow1}\frac{\log T(r,B')}{\log t(r)}=\beta,
  \end{equation*}
  where $t(r)=\log\frac{1}{1-r}$. In particular, $\rho_{\log}(B')=\beta$.

  \item[(v)] For every positive $X'$-computable real $\alpha$, there is an $X$-computable meromorphic function $F$ on $\mathbb C$, with infinitely many poles, such that
  \begin{equation*}
    \lim_{R\to+\infty}\frac{\log T(R,F)}{\log R}=\alpha.
  \end{equation*}
  For $\alpha<1$, the half-plane representation in Theorem~D can also be retained, with an $X$-computable Blaschke product. The extension to arbitrary positive $\alpha$ is as in Remark~\ref{rem:arbitrary-meromorphic-order}.
\end{enumerate}
The constructions are uniform from $X$-oracle programs for the convergent rational approximations and rational bounds as in the original theorems; in~(iii), the approximation must be nonincreasing.

The complexity conclusion of Theorem~B also relativizes. For each invariant $\mathcal I$ listed there and each $X$-computable nondecreasing $\mathsf T\:\mathbb N\to\mathbb N$, there is an entire function $f$, polynomial-time computable relative to $X$, for which $\mathcal I(f)$ is $X$-computable, but every oracle-$X$ algorithm approximating $\mathcal I(f)$ within $2^{-n}$ takes more than $\mathsf T(n)$ steps for infinitely many~$n\in\N$.

To obtain these statements, for a real target, choose a rational interval containing
the target and project the approximating sequence onto that interval.
This preserves the limit and any required monotonicity.
In~(ii), the convergence of the complex sequence ensures that it has
a rational bound $B$. Then simply run the algorithms in the proofs below with oracle $X$.

Each invariant in~(i), (ii), (iv), and~(v) can have any prescribed Turing degree below or equal to $\deg_T(X')$; the two degrees in~(iv) may be prescribed independently. Although $\alpha$ in~(iii) is required to be upper semicomputable, it still allows degree below or equal to $\deg_T(X')$. Indeed, for each oracle $Y\le_T X$, the real
\begin{equation*} 
  \omega_Y=\sum_{e\in Y'}3^{-(e+1)}
\end{equation*}
has degree $\deg_T(Y')\leq\deg_T(X')$. It admits a nondecreasing rational approximation computable
relative to $Y$ and hence relative to $X$. Rational affine changes place this value in the required intervals, and a decreasing affine change gives the approximation needed for~(iii).

	\section{Entire-function constructions}
	\label{sec:entire}
	
	We first show a lemma which separates the cost of finding the next input term from the accuracy of local analytic approximation.
	
	\begin{lemma}
		\label{lem:simulation}
		From a program computing a sequence $u_j\in\Q(\I)$, $j\in \N_0$, one can uniformly construct a polynomial-time computable sequence $v_k\=u_{\iota(k)}\in\Q(\I)$, $k\in\N_0$, where $\iota\colon\N_0\to\N_0$ is nondecreasing and tends to infinity. In particular, if $\{u_j\}_{j\in\N_0}$ converges as $j\to +\infty$, then $\lim_{k\to +\infty}v_k=\lim_{j\to+\infty}u_j$. If $\{u_j\}_{j\in\N_0}$ is real-valued and nondecreasing (resp.\ nonincreasing), then so is $\{v_k\}_{k\in\N_0}$.
	\end{lemma}
	
	\begin{proof}
		Let $\mathcal A$ be the program computing $\{u_j\}_{j\in\N_0}$, and set $\iota(0)\=0$ and $v_0\=u_0$. For each $k\in\N$, put 
		\begin{equation*}
			L(k)\=\{j\in\N:1\leq j\leq k,\ \mathcal{A}\text{ halts within }k\text{ steps on input }j\}
		\end{equation*}
		and $\iota(k)\=\max(\{0\}\cup L(k))$. Note that $L(k)\subseteq L(k+1)$ for each $k\in\N$. Then $\iota$ is a nondecreasing function. As $\mathcal A$ will halt on every integer input, $\iota(k)\to+\infty$ as $k\to+\infty$. Hence, $\lim_{k\to +\infty}v_k= u$ whenever $\lim_{j\to +\infty}u_j= u$, and $v_k$ inherits the monotonicity of $u_j$.
		
		On input $k\in\N$, compute $u_0$ and simulate each input $j=1,\,2,\,\ldots,\,k$ for $k$ steps. For the fixed input program, computing $u_0$ has constant cost. The remaining simulations use at most $k^2$ simulated steps, with polynomial overhead, and their completed outputs have length at most $k$. Hence the exact output $v_k$ is obtained in polynomial time. The polynomial and its constants may depend on the supplied program.
	\end{proof}
	
	Next, a classical Taylor estimate that will be used repeatedly to control the degree of the polynomial approximations in the constructions below is recorded here. 
	For $M,\,R>0$, if $h$ is entire and $\norm{h}_{2R}\leq M$, Cauchy's estimate gives
	\begin{equation}
		\Normbigg{h-\sum_{j=0}^{D}\frac{h^{(j)}(0)}{j!}z^j}_R
		\leq M2^{-D}\quad\text{ for each }D\in\N_0.
		\label{eq:Taylor}
	\end{equation}
	
	\subsection{Prescribed order and zero exponent}
	\label{sec:orderzeros}
	\begin{proof}[\textbf{Proof of Theorem~\ref{thm:entire}~(i)}]
		 The idea is to encode the prescribed order in the multiplicities of zeros on a sequence of circles while ensuring effective convergence of the product on compact disks. We first apply Lemma~\ref{lem:simulation} to obtain a polynomial-time computable rational sequence $\{r_k\}_{k\in\N_0}$ in $[a,b]$ with $\lim_{k\to+\infty}r_k=\alpha$. 
		Let $d$ be an integer with $d\geq b+1$, and put
		\begin{equation}
			P(z)\=\prod_{k=1}^{+\infty}\biggl(1+\frac{z^d}{2^{dk}}\biggr)^{m_k},\quad\text{ where }m_k\=2^{\lfloor kr_k\rfloor}.
			\label{eq:zeroproduct}
		\end{equation}
		For each $k\in\N$, since $r_k\leq b\leq d-1$, we have $m_k2^{-dk}\leq 2^{-k}$.
		
		Then, we show that (\ref{eq:zeroproduct}) defines an entire function. 
		Indeed, for each $K\in\N$, write $P_K(z)\=\prod_{k=1}^{K}\bigl(1+\bigl(z\big/2^k\bigr)^d\bigr)^{m_k}$. 
		Using the inequality $t\leq e^t-1\leq te^t$ for $t\geq0$, we obtain that for each $R>0$,
		\begin{equation*}
			\begin{aligned}
				\sum_{k=1}^{+\infty}\sup_{\abs{z}\leq R}
				\Absbig{\bigl(1+z^d2^{-dk}\bigr)^{m_k}-1}
				& = \sum_{k=1}^{+\infty}\bigl(\bigl(1+R^d2^{-kd}\bigr)^{m_k}-1\bigr)\\
				& \leq\sum_{k=1}^{+\infty}
				\bigl(e^{R^dm_k2^{-dk}}-1\bigr)\leq R^de^{R^d}\sum_{k=1}^{+\infty}m_k2^{-dk}.
			\end{aligned}
		\end{equation*}
		Hence, it follows from $m_k2^{-dk}\leq 2^{-k}$ for each $k\in\N$ that $P_K$ converges locally uniformly as $K\to+\infty$ and defines an entire function $P$.
		
		Now we prove that $\lambda_Z(P)=\lim_{r\to+\infty}\frac{\log T(r,P)}{\log r}=\alpha$.
		For the entire function $P$, it follows from Hurwitz's theorem and (\ref{eq:zeroproduct}) that there are exactly $m_kd$ zeros on $\bigl\{z\in\C:\abs{z}=2^k\bigr\}$, counted with multiplicity for each $k\in\N$, and no other zeros. 
			Fix $0<\varepsilon<\min\{\alpha,\,(d-b)/2\}$.
			
			Since $r_k\to\alpha$ as $k\to+\infty$, there exists $N(\varepsilon)\in\N$ such that
			\begin{equation}\label{eq:multiplicity}
				2^{k(\alpha-\varepsilon)-1}
				\leq m_k\leq2^{k(\alpha+\varepsilon)}\quad\text{ for each integer }k\geq N(\varepsilon).
			\end{equation}
			For $s>0$, we have $\sum_j\abs{z_j}^{-s}=d\sum_{k=1}^{+\infty}m_k2^{-ks}$, where the sum ranges over all nonzero zeros $z_j$ of $P$, counted with multiplicity. 
			By \eqref{eq:multiplicity}, this sum converges if $s>\alpha+\varepsilon$ and diverges if $0<s<\alpha-\varepsilon$.
			Hence, by \eqref{eq:defofzeroexponent}, we have $\alpha-\varepsilon\leq\lambda_Z(P)\leq\alpha+\varepsilon$.
			
			Take $R(\varepsilon)\=2^{N(\varepsilon)+1}$ and consider $R\geq R(\varepsilon)$.
			Let $L\=\lfloor\log_2R\rfloor-1$. 
			Then by Jensen's formula, \eqref{eq:eqdefofN}, \eqref{eq:zeroproduct}, and (\ref{eq:multiplicity}), we have
			\begin{equation*}
				T(R,P)\geq N(R,1/P)\geq dm_{L}\log 2\geq d 2^{L(\alpha-\varepsilon)-1} \log 2\geq\frac{d\log 2}{2\cdot 4^{\alpha}}R^{\alpha-\varepsilon}.
			\end{equation*}
			Hence, we obtain that $\liminf_{R\to+\infty}\frac{\log T(R,P)}{\log R}\geq\alpha-\varepsilon$.
			
			On the other hand, since $p\=\frac{\alpha+2\varepsilon}{d}\in(0,1)$, we have $\log(1+x)\leq\frac{x^p}{p}$ for each $x\geq 0$. Moreover, by \eqref{eq:multiplicity}, we obtain that $C_{\varepsilon}\=\sum_{k=1}^{+\infty}m_k2^{-k(\alpha+2\varepsilon)}$ is finite and independent of $R$. 
			Thus, the definition of $P(z)$ in \eqref{eq:zeroproduct} gives
			\begin{equation*}
				\begin{aligned}
					T(R,P) & \leq\log M(R,P)
					=\sum_{k=1}^{+\infty}m_k\log\bigl(1+R^d 2^{-kd}\bigr) \\
					&\leq\frac{1}{p}R^{\alpha+2\varepsilon}
					\sum_{k=1}^{+\infty}m_k2^{-k(\alpha+2\varepsilon)}
					=\frac{C_\varepsilon}{p} R^{\alpha+2\varepsilon}.
					\end{aligned}
				\end{equation*}
			Then we have $\limsup_{R\to+\infty}\frac{\log T(R,P)}{\log R}\leq\alpha+2\varepsilon$. Therefore, by letting $\varepsilon\downarrow 0$, we have $\rho(P)=\alpha$ and $\log T(R,P)/\log R\rightarrow\alpha$ as $R\rightarrow +\infty$.
		
		Finally, we design a program computing $P$ in polynomial time. Choose an integer $K$ effectively such that $R^d2^{-K}\leq 1$. The product inequality $\Absbig{\prod_{j=1}^{+\infty}(1+w_j)-1}\leq\exp\bigl(\sum_{j=1}^{+\infty}\abs{w_j}\bigr)-1$,
		with factors repeated according to multiplicity, yields
		\begin{align}
				\norm{P-P_K}_R 
                &\leq \norm {P_K}_R \Biggl(\prod_{k=K+1}^{+\infty}\bigl(1+R^d 2^{-kd}\bigr)^{m_k}-1\Biggr)  \label{eq:Pbound}\\
				& \leq e^{R^d}\Bigl(e^{\sum_{k=K+1}^{+\infty}m_{k}R^{d}/2^{kd}}-1\Bigr)  
				\leq e^{R^d}\Bigl(e^{R^d 2^{-K}}-1\Bigr)
				\leq \frac{2e^{R^d}R^d}{2^K}.  \notag
		\end{align}
		Choose $K\geq1$ with $K=\bigO\bigl(n+R^d\bigr)$ so that the right-hand side is less than $2^{-n-1}$. By \eqref{eq:Taylor}, the degree-$D$ Taylor polynomial $P_{K,D}$ of $P_K$ has error at most $e^{(2R)^d}2^{-D}$ on the same disk. Taking $D\geq1$ with $D=\bigO\bigl(n+R^d\bigr)$ makes this strictly less than $2^{-n-1}$. Hence
		$\norm{P-P_{K,D}}_{R}<2^{-n}$.
		
		Write $P_{K,D}(z)=\sum_{q=0}^Dc_qz^q$. The binomial expansion
		\begin{equation*}
			P_K(z)=\prod_{k=1}^K\sum_{\ell_k=0}^{m_k}
			\binom{m_k}{\ell_k}\frac{z^{d\ell_k}}{2^{dk\ell_k}}
		\end{equation*}
		shows that $c_q$ is a sum over integer tuples $(\ell_1,\ell_2,\ldots,\ell_K)$ satisfying $0\leq\ell_k\leq m_k$ and $d\sum_{k=1}^K\ell_k=q$. Each summand has a denominator $2^{d\sum_{k=1}^Kk\ell_k}$, where $d\sum_{k=1}^Kk\ell_k\leq Kq\leq KD$, so the reduced denominator of $c_q$ divides $2^{KD}$. Moreover, since all coefficients of $P_K$ are nonnegative, we have
		\begin{equation*}
			0\leq c_q\leq P_{K,D}(1)\leq P_K(1)
			\leq\exp\Biggl(\sum_{k=1}^Km_k2^{-dk}\Biggr)
			\leq\exp\Biggl(\sum_{k=1}^K2^{-k}\Biggr)<e.
		\end{equation*}
		Writing $c_q=A_q/B_q$ in lowest terms with $B_q\geq1$, we obtain $B_q\leq2^{KD}$ and $0\leq A_q<eB_q\leq e2^{KD}$. Thus both the numerator and the denominator have $\bigO(KD)$ bits. The preceding bit-length bound also holds for the truncated powers and partial products, since the exponent of the $k$th factor never exceeds $m_k$.
		
		Since $m_k=2^{\lfloor kr_k\rfloor}$, the degree-$D$ truncation of $\bigl(1+2^{-dk}z^d\bigr)^{m_k}$ requires $\lfloor kr_k\rfloor$ repeated squarings, with truncation at degree $D$ after each squaring. Multiplying the resulting $K$ polynomials, with the same truncation, gives $P_{K,D}$. The total number of polynomial multiplications is therefore
		\begin{equation*}
			\sum_{k=1}^K\lfloor kr_k\rfloor+K-1=\bigO\bigl(K^2\bigr).
		\end{equation*}
		Each multiplication requires $\bigO\bigl(D^2\bigr)$ rational operations. Since $r_1,\,r_2,\,\ldots,\,r_K$ are computable in time polynomial in $K$ and $K,D=\bigO\bigl(n+R^d\bigr)$, $P$ is polynomial-time computable.
	\end{proof}
	
	\subsection{A prescribed limit on the positive ray}
	\begin{proof}[\textbf{Proof of Theorem~\ref{thm:entire}~(ii)}]
		Apply Lemma~\ref{lem:simulation} to obtain a polynomial-time computable sequence $\{r_k\}_{k\in\N_0}$ in $\{z\in\C:\abs{z}\leq B\}$ with $\lim_{k\to+\infty}r_k=A$. The construction is motivated by the telescoping sum of the successive differences $r_k-r_{k-1}$.
		Set
		\begin{equation}
			H(z)
			\=r_0+\sum_{k=1}^{+\infty}(r_k-r_{k-1})\Bigl(1-e^{-z/2^k}\Bigr).
			\label{eq:ray}
		\end{equation}
		Since for each $k\in\N$, $\abs{r_k-r_{k-1}}\leq2B$, and for each $\abs{z}\leq R$,
		\begin{equation*}
			\Absbig{1-e^{-z/2^k}}
			=\Absbigg{\frac{z}{2^k}\int_{0}^{1}\!e^{-tz/2^k}\dd t}\leq Re^R2^{-k},
		\end{equation*}
		the series converges absolutely and uniformly locally, which implies that $H$ is entire.
		Besides, its truncation $H_K$ satisfies
		\begin{equation}
			\norm{H-H_K}_R\leq2BRe^R2^{-K} \quad\text{ and }\quad
			\norm{H_K}_{2R}\leq B+4BRe^{2R}.
			\label{eq:raybounds}
		\end{equation}
		
		Now we prove that $\lim_{x\to+\infty}H(x)=A$. 
		Indeed, for each $x>0$,
		\begin{equation}
			H(x)=r_0e^{-x/2}
			+\sum_{k=1}^{+\infty}r_k\Bigl(e^{-x/2^{k+1}}-e^{-x/2^k}\Bigr).
		\end{equation}
		This is a convex average of the sequence $\{r_k\}_{k\in\N_0}$. Fix $\varepsilon>0$, and take $J\in\N$ with $\abs{r_k-A}<\varepsilon$ for each integer $k>J$. 
		Then we obtain that
		\begin{equation*}
			\begin{aligned}
				\abs{H(x)-A} &\leq \Absbigg{(r_{0}-A)e^{-x/2}+\biggl(\sum_{k=1}^{J}+\sum_{k=J+1}^{+\infty}\biggr)(r_k-A)\Bigl(e^{-x/2^{k+1}}-e^{-x/2^k}\Bigr)}\\
				&\leq 2Be^{-x/2^{J+1}}+\varepsilon\Bigl(1-e^{-x/2^{J+1}}\Bigr)\leq 2Be^{-x/2^{J+1}}+\varepsilon.
			\end{aligned}
		\end{equation*}
		Letting $x\to+\infty$ and then $\varepsilon\downarrow0$ gives $\lim_{x\to+\infty}H(x)=A$.
		
		Finally, we design a program computing $H$ in polynomial time. Choose $K\in\N$ with $K=\bigO(R+n)$ so that the first estimate in \eqref{eq:raybounds} gives $\norm{H-H_K}_R<2^{-n-1}$. Let $H_{K,D}(z)=\sum_{j=0}^Dc_jz^j$ be the degree-$D$ Taylor polynomial of $H_K$. By \eqref{eq:Taylor} and the bound for $\norm{H_K}_{2R}$ in \eqref{eq:raybounds}, choose $D\geq1$ with $D=\bigO(R+n)$ so that $\norm{H_K-H_{K,D}}_R<2^{-n-1}$. Hence $\norm{H-H_{K,D}}_R<2^{-n}$, and the coefficients are
		\begin{equation*}
			c_0=r_0\quad\text{ and }\quad
			c_j=\frac{(-1)^{j+1}}{j!}
			\sum_{k=1}^K\frac{r_k-r_{k-1}}{2^{kj}},
			\quad 1\leq j\leq D.
		\end{equation*}
		Let $L_K$ be the product of the denominators of the real and imaginary parts of $r_0,\,r_1,\,\ldots,\,r_K$. A common denominator for the real and imaginary parts of all $c_j$ is $D!\,2^{KD}L_K$. Since the $r_k$ are computable in time polynomial in $k$, this common denominator has binary length polynomial in $K+D$. The coefficient formula gives $\abs{c_j}\leq 2B$ for $0\leq j\leq D$, so the corresponding numerators also have polynomial binary length. The partial sums over $k$ have the same denominator and magnitude bounds. Thus the coefficients are computed exactly with $\bigO(KD)$ rational operations on numbers of polynomial bit length. Since $K,D=\bigO(R+n)$, $H$ is polynomial-time computable.
	\end{proof}
	
	\begin{rem}
		The finite positive-ray limits of polynomial-time computable entire functions are exactly the limit computable complex numbers. Sufficiency follows from the above construction, using a rational bound for the chosen convergent sequence.  Conversely, if a computable entire function $f$ has finite positive-ray limit $A$, rational approximations to $f(k)$ with error less than $2^{-k}$ form a computable sequence converging to $A$.
	\end{rem}
	
	\subsection{A prescribed deficiency}
    
	To prescribe the deficiency at zero, we need to control the counting function and the characteristic function simultaneously. The following lemma provides some estimates needed for this purpose.
	
	\begin{lemma}\label{lem:sine}
		Define the entire function $S$ by
		$S(w)\=\sinh(w)/w$ for $w\neq0$ and $S(0)\=1$.
		Let $q>0$. Then the following hold:
		\begin{enumerate}
			\item The meromorphic function
			$z\mapsto1/S(z/q)$ on $\C$ satisfies
			\begin{equation*}
			0\leq N(r,1/S(z/q))\leq2r/(\pi q)\quad\text{ for each }r>0, 
			\end{equation*}
			and
			$N(r,1/S(z/q))/r\to2/(\pi q)$
			as $r\to+\infty$.
			
			\item As $r\to+\infty$, the functions
			$\theta\mapsto\frac1r\log\Absbig{S\bigl(re^{\I\theta}\big/q\bigr)}$,
			interpreted almost everywhere, converge in
			$L^1[0,2\pi]$ to the function
			$\theta\mapsto\abs{\cos\theta}/q$.
			Moreover, for each $r>0$,
			\begin{equation*}
			\frac1r\int_0^{2\pi}\!
			\Absbig{\log\Absbig{S\bigl(re^{\I\theta}\big/q\bigr)}}
			\dd\theta
			\leq\frac{4\pi}{q}.
			\end{equation*}
		\end{enumerate}
	\end{lemma}
	
	\begin{proof}
		(i) The zeros of $S(z/q)$ are $\pm n\pi\I q$,
		$n\in\N$, and all are simple.
		Fix $r>0$ and put $\nu\=r/(\pi q)$. 
		Then
		\begin{equation*}
		N(r,1/S(z/q))
		=2\sum_{n=1}^{\lceil\nu\rceil-1}\log(\nu/n),
		\end{equation*}
		where an empty sum is understood to be zero. 
		Hence, if $0<\nu\leq1$, this counting function is zero.
		If $\nu\geq1$, monotonicity of
		$t\mapsto\log(\nu/t)$ gives
		\begin{equation*}
		\nu-1-\log\nu
		=\int_1^\nu\! \log(\nu/t)\dd t
		\leq\sum_{n=1}^{\lceil\nu\rceil-1}\log(\nu/n)
		\leq\int_0^\nu \!\log(\nu/t)\dd t
		=\nu.
		\end{equation*}
		Thus, $0\leq N(r,1/S(z/q))\leq2\nu$
		for each $\nu>0$. For $\nu\geq1$, we also have
		\begin{equation*}
		0\leq2\nu-N(r,1/S(z/q))
		\leq2(1+\log\nu).
		\end{equation*}
		Since $\nu=r/(\pi q)$, dividing by $r$
		and letting $r\to+\infty$ proves (i).
		
		(ii) Let $t>0$. Put
		$u_t(\theta)\=t^{-1}\log\abs{S\bigl(te^{\I\theta}\bigr)}$.
		The logarithmic singularities of $u_t$ at the zeros of
		$\theta\mapsto S\bigl(te^{\I\theta}\bigr)$ are integrable.
		Hence, $u_t\in L^1[0,2\pi]$.
		For each $w\in\C$, since
		$S(w)=\int_0^1 \! \cosh(sw)\dd s$,
		and $\abs{\cosh(sw)}\leq e^{s\abs{\operatorname{Re}w}}$
		for $s\in[0,1]$, we obtain
		$\abs{S(w)}
		\leq\int_0^1 \! e^{s\abs{\operatorname{Re}w}}\dd s
		\leq e^{\abs{\operatorname{Re}w}}.$
		Thus, $u_t(\theta)\leq\abs{\cos\theta}\leq1$ for almost every $\theta\in[0,2\pi]$.
		On the other hand, it follows from Jensen's formula, $S(0)=1$, and Lemma~\ref{lem:sine}~(i) with $q=1$ that
		\begin{equation*}
		\int_0^{2\pi} \! u_t(\theta)\dd\theta
		=\frac{2\pi}{t}N(t,1/S)\geq0.
		\end{equation*}
		Consequently, we have
		\begin{equation*}
		\begin{aligned}
			\norm{u_t}_{L^1[0,2\pi]}
			&\leq4\pi-\int_0^{2\pi} \! u_t(\theta)\dd\theta 
            \leq4\pi\quad\text{ and}\\
			\norm{u_t-\abs{\cos\theta}}_{L^1[0,2\pi]}
			&=\int_0^{2\pi} \! (\abs{\cos\theta}-u_t(\theta))\dd\theta
            =4-\frac{2\pi}{t}N(t,1/S).
		\end{aligned}
		\end{equation*}
		Moreover, it follows from Lemma~\ref{lem:sine}~(i) with $q\=1$ that the functions $u_t(\theta)$ converge to $\abs{\cos\theta}$ as $t\to+\infty$ in $L^1[0,2\pi]$.
		
		Finally,
		$\frac{1}{r}\log\Absbig{S\bigl(re^{\I\theta}\big/q\bigr)}
		=\frac{1}{q}u_{r/q}(\theta)$ for all $\theta\in[0,2\pi]$.
		This identity yields both conclusions in (ii).
	\end{proof}
	
	\begin{proof}[\textbf{Proof of Theorem~\ref{thm:entire}~(iii)}]
		Apply Lemma~\ref{lem:simulation} to $\{(1-u_j)/(1+u_j)\}_{j\in\N_0}$. This gives a nondecreasing sequence of polynomial-time computable rationals $\{r_k\}_{k\in\N_0}$ satisfying that 
		\begin{equation*}
		0<r_k<1\quad\text{ for each }k\in\N_0,\text{ and }\lim_{k\to+\infty}r_k=\beta\=\frac{1-\alpha}{1+\alpha}.
		\end{equation*}
		Put $r_{-1}\=0$ and write $r_k-r_{k-1}=s_k/t_k$ in lowest terms, with $t_k\=1$ if the increment vanishes. 
		Define
		\begin{equation}
			P(z)\=\prod_{k=0}^{+\infty}S\biggl(\frac{z}{R_k}\biggr)^{m_k}\quad\text{ and }\quad 
			G(z)\=e^zP(z),
			\label{eq:defproduct}
		\end{equation}
		where $R_k\=2^{k+4}t_k$ and $m_k\=2^{k+4}s_k$.
		These choices make the multiplicities integral while guaranteeing
		\begin{equation}
			\sum_{k=0}^{+\infty}\frac{m_k}{R_k}=\beta \quad\text{ and }\quad
			\sum_{k=K+1}^{+\infty}\frac{m_k}{R_k^2}\leq2^{-K-4}\quad\text{ for each }K\in\N.
			\label{eq:moments}
		\end{equation}
		The second estimate uses $m_k/R_k\leq1$ and $R_k\geq2^{k+4}$ for each $k\in\N$. The two estimates in ~\eqref{eq:moments} serve different purposes. The first determines the growth of $P(z)$, whereas the second provides an effective tail estimate for its approximation on compact disks.
		Moreover, by considering the power series of the function $S(w)=\sinh(w)/w$, it is not hard to see that
		\begin{equation}\label{eq:propertiesofS}
		\abs{S(w)-1}\leq \abs{w}^2\quad\text{ for each }\abs{w}\leq 1/2,\quad\text{ and }\quad\abs{S(w)}\leq e^{\abs{w}}.
		\end{equation}
		
		First, we prove that $P$ is entire. 
		Fix $R>0$ and choose $k_0$ such that $R_k\geq2R$ and $R^2m_k\big/R_k^2\leq1$ for each integer $k\geq k_0$. 
		Thus, by \eqref{eq:propertiesofS}, for each integer $k\geq k_0$ and each $z$ with $\abs{z}\leq R$, we have 
		$\abs{S(z/R_k)-1}\leq \abs{z/R_k}^2\leq R^2\big/R_k^2$.
		Note that $\abs{(1+z)^m-1}\leq (1+\abs{z})^m-1\leq e^{m\abs{z}}-1\leq em\abs{z}$ for each $m\in\N_0$ and each $z\in\C$ with $m\abs{z}\leq 1$.
		Then since $R^2m_k\big/R_k^2\leq 1$ for each integer $k\geq k_0$, it follows from (\ref{eq:moments}) that
		\begin{equation*}
			\begin{aligned}
				\sum_{k=k_0}^{+\infty}\sup_{\abs{z}\leq R}\abs{S(z/R_k)^{m_k}-1}\leq \sum_{k=k_0}^{+\infty}\Bigl(e^{R^2m_k/R_k^2}-1\Bigr) \leq eR^2\sum_{k=k_0}^{+\infty}\frac{m_k}{R_k^2}<+\infty.
			\end{aligned}
		\end{equation*}
		Thus, $P(z)$ and $G(z)=e^zP(z)$ are both entire. 
		
		For each $K\in\N_0$, put
		$G_K(z)\=e^z\prod_{k=0}^{K}S(z/R_k)^{m_k}$.
		By (\ref{eq:moments}) and (\ref{eq:propertiesofS}), we obtain
		$\abs{G_K(z)}\leq e^{(1+\beta)\abs{z}}$ for each $z\in\C$.
		Note that the functions $G_K$ converge to $G$ locally uniformly. Then by $0<\beta<1$, we conclude that
		\begin{equation}\label{eq:Gbound}
				\abs{G(z)}\leq e^{(1+\beta)\abs{z}}
				\leq e^{2\abs{z}} \quad \text{ and } \quad
				\abs{G_K(z)}\leq e^{(1+\beta)\abs{z}}
				\leq e^{2\abs{z}}
		\end{equation}
		for all $z\in\C$ and $K\in\N_0$.
        
		Next, we prove $\delta(0,G)=\alpha$.
		For each $k\in\N_0$ and each $r>0$, put
		\begin{equation*}
		u_{k,r}(\theta)\=
		\frac{m_k}{r}\log\Absbig{S\bigl(re^{\I\theta}\big/R_k\bigr)}\quad\text{ for each }\theta\in[0,2\pi].
		\end{equation*}
		Lemma~\ref{lem:sine}~(ii) with $q\=R_k$ gives
		\begin{align}
		u_{k,r}\to
		\frac{m_k}{R_k}\abs{\cos\theta}
		\quad &\text{ in }L^1[0,2\pi]
		\quad\text{ as }r\to+\infty,\text{ and}\label{eq:convergeofu}\\
		\norm{u_{k,r}}_{L^1[0,2\pi]}\leq\frac{4\pi m_k}{R_k}
		\quad&\text{ for each }r>0.\label{eq:upperboundofu}
		\end{align}
		Hence \eqref{eq:moments} implies
		$\sum_{k=0}^{+\infty}\norm{u_{k,r}}_{L^1[0,2\pi]}\leq4\pi\beta$
		for each $r>0$.
		For fixed $r>0$, Tonelli's theorem shows that
		$\sum_{k=0}^{+\infty}\abs{u_{k,r}(\theta)}$ is integrable.
		Thus, $\sum_{k=0}^{+\infty}u_{k,r}$ converges absolutely
		almost everywhere and in $L^1[0,2\pi]$.
		Combined with (\ref{eq:defproduct}), this gives
		\begin{equation*}
		\frac1r\log\Absbig{P\bigl(re^{\I\theta}\bigr)}
		=\sum_{k=0}^{+\infty}u_{k,r}(\theta)\quad\text{ for almost every }\theta\in[0,2\pi]\text{ and in }L^1[0,2\pi].
		\end{equation*}
		Hence, for each $J\in\N_0$, the triangle inequality, (\ref{eq:moments}), (\ref{eq:upperboundofu}), and the equality $\norm{ \cos\theta }_{L^1[0,2\pi]}=4$ give
		\begin{equation*}
		\begin{aligned}
			&\Normbigg{\frac1r\log\Absbig{P\bigl(re^{\I\theta}\bigr)}
				-\beta\abs{\cos\theta}}_{L^1[0,2\pi]}\\
			&\qquad\leq
			\sum_{k=0}^{J}
			\Normbigg{u_{k,r}-\frac{m_k}{R_k}\abs{\cos\theta}}_{L^1[0,2\pi]}
			+(4\pi+4)\sum_{k=J+1}^{+\infty}\frac{m_k}{R_k}.
		\end{aligned}
		\end{equation*}
		For fixed $J\in\N_0$, by (\ref{eq:convergeofu}), every term in the finite sum tends to $0$ as $r\to+\infty$.
		By (\ref{eq:moments}), the remaining tail tends to zero as $J\to+\infty$.
		Consequently,
		\begin{equation}\label{eq:indicator}
			\frac1r\log\Absbig{P\bigl(re^{\I\theta}\bigr)}
			\to\beta\abs{\cos\theta}
			\quad\text{ in }L^1[0,2\pi]
			\quad\text{ as }r\to+\infty.
		\end{equation}
		
		For $a\in\R$, write $a^+\=\max\{a,\,0\}$. 
		Define for $\theta\in[0,2\pi]$, $h(\theta)\=\cos\theta+\beta\abs{\cos\theta}$. 
		Then it is not hard to derive from $\beta\in(0,1)$ that 
		\begin{equation}\label{eq:integrationofh}
		\int_0^{2\pi}\!h(\theta)\dd\theta=4\beta
		\quad\text{ and }\quad 
		\int_0^{2\pi}\! h(\theta)^+\dd\theta=2(1+\beta).
		\end{equation}
		
		For each $r>0$ and each $\theta\in[0,2\pi]$, define
		$h_r(\theta)\=\frac{1}{r}\log\Absbig{G\bigl(re^{\I\theta}\bigr)}$.
		Since $G(z)=e^zP(z)$, we have
		$h_r(\theta)=\cos\theta+\frac{1}{r}\log\Absbig{P\bigl(re^{\I\theta}\bigr)}$.
		Thus, \eqref{eq:indicator} gives $h_r\to h$ in $L^1[0,2\pi]$, as $r\to+\infty$ and hence, $h_r^+\to h^+$ in $L^1[0,2\pi]$, as $r\to+\infty$.
		Moreover, $G$ is entire and $G(0)=1$.
		Jensen's formula and the definition of $T$ therefore give for each $r>0$,
		\begin{equation*}
		\frac{N(r,1/G)}{r}
		=\frac1{2\pi}\int_0^{2\pi}\! h_r(\theta)\dd\theta
		\quad\text{ and }\quad
		\frac{T(r,G)}{r}
		=\frac1{2\pi}\int_0^{2\pi}\! h_r(\theta)^+\dd\theta.
		\end{equation*}
		Hence, the $L^1$ convergence of $h_r$ and $h_r^+$ now yields
		\begin{equation}\label{eq:NT}
			N(r,1/G)=\frac{2\beta}{\pi}r+o(r)
			\quad\text{ and }\quad
			T(r,G)=\frac{1+\beta}{\pi}r+o(r)
			\quad\text{ as }r\to+\infty.
		\end{equation}
		Since $(1+\beta)/\pi>0$, the quotient
		$N(r,1/G)/T(r,G)$ converges to $2\beta/(1+\beta)$.
		By the definition of deficiency and
		$\beta=(1-\alpha)/(1+\alpha)$, we obtain
		\begin{equation*}
		\delta(0,G)
		=1-\frac{2\beta}{1+\beta}
		=\frac{1-\beta}{1+\beta}
		=\alpha.
		\end{equation*}
		
		Finally, \eqref{eq:Gbound} gives $M(r,G)\leq e^{2r}$ for each $r>0$, so $G$ has finite exponential type. Now
		\eqref{eq:NT} gives $\lim_{r\to+\infty}\frac{\log T(r,G)}{\log r}=1$,	and hence, $\rho(G)=1$.
		
		It remains to show that $G$ is polynomial-time computable. Choose $K\in\N$ so that $R\big/2^{K+5}\leq1\big/2$ and $R^2 2^{-K-4}\leq1$. By \eqref{eq:propertiesofS}, \eqref{eq:moments}, and the product estimate in part~(i),
		\begin{equation*}
			\norm{G-G_K}_R
			\leq e^{2R}\biggl(\exp\biggl(R^2\sum_{k=K+1}^{+\infty}\frac{m_k}{R_k^2}\biggr)-1\biggr)
			\leq2R^2e^{2R}2^{-K}.
		\end{equation*}
		Taking $K=\bigO(R+n)$ makes $\norm{G-G_K}_R<2^{-n-1}$. Let $G_{K,D}$ be the degree-$D$ Taylor polynomial of $G_K$. By \eqref{eq:Gbound} and \eqref{eq:Taylor}, $\norm{G_K-G_{K,D}}_R\leq e^{4R}2^{-D}<2^{-n-1}$ for a suitable $D\in\N$ with $D=\bigO(R+n)$. Hence $\norm{G-G_{K,D}}_R<2^{-n}$. Thus, $G$ is computable.
		
		The integers $R_k$ and $m_k$, $0\leq k\leq K$, have bit length polynomial in $K$, since the $r_k$ are computable in time polynomial in $k$. The series $S(z/R_k)=\sum_{j=0}^{+\infty}z^{2j}\big/\bigl((2j+1)!R_k^{2j}\bigr)$ shows that a term of degree at most $D$ in the expansion of $G_K$ involves at most $D$ nonconstant Taylor terms. Each $R_k$ has exponent at most $D$ in the denominator of a product term. Thus a common denominator for the coefficients of $G_{K,D}$ is
		\begin{equation*}
			((D+1)!)^D\prod_{k=0}^{K}R_k^D,
		\end{equation*}
		whose bit length is polynomial in $K+D$. The Taylor coefficients of $e^z$ and $S(z/R_k)$ are nonnegative. As in part~(i), the coefficients of the truncated powers and partial products are therefore at most $G_K(1)\leq e^2$. The same common denominator is valid for these coefficients, so their numerators also have polynomial bit length. Repeated squaring according to the binary expansions of $m_k$, followed by truncated multiplication, therefore computes $G_{K,D}$ in time polynomial in $K+D$. Since $K,D=\bigO(R+n)$, $G$ is polynomial-time computable.
	\end{proof}

	\subsection{The non-computability and complexity consequences}
	The analytic constructions above use only finite input data for local approximation.
	Non-computability enters solely through the limit of the input sequence.
	
	\begin{lemma}
		\label{lem:slow}
		Let $a<b$ be rational.
		\begin{enumerate}
			\item There is a computable nondecreasing rational sequence in $(a,b)$ with non-computable limit in $(a,b)$.
			\item Uniformly from a program for a computable nondecreasing $\mathsf T\:\N\to\N$, one can construct a computable real $x\in(a,b)$ with time complexity bounded below by $\mathsf T$, together with two computable rational sequences that both tend to $x$ and are nonincreasing and nondecreasing, respectively. The same lower bound holds for algorithms that output complex rational approximations to $x$.
		\end{enumerate}
	\end{lemma}
	
	\begin{proof}
		Part (i) is Specker's theorem \cite{Specker49}, followed by a rational affine change of variables into a closed subinterval of $(a,b)$.
		
		For (ii), choose a nondegenerate closed dyadic interval $I_0\subseteq (a,b)$ and an effective enumeration $\{M_s\}_{s\in\N_0}$ in which every machine occurs infinitely often. Suppose $I_s=[\ell_s,\ell_s+L_s]$ has been chosen. Choose $n_s>s$ with $2^{1-n_s}<L_s/2$, and simulate $M_s$ on input $n_s$ for $\mathsf T(n_s)$ steps. If it halts with a valid rational or complex rational output $d_s$, set $E_s\=[\operatorname{Re}d_s-2^{-n_s},\operatorname{Re}d_s+2^{-n_s}]$. Otherwise, set $E_s\=\emptyset$.
		
		The left and right closed quarters of $I_s$ are separated by $L_s/2$, so at least one misses $E_s$. Choose that quarter as $I_{s+1}$, giving priority to the left one. The intervals are effective and nested, with length $4^{-s}L_0$. Their intersection is a computable real $x\in(a,b)$, and their endpoints converge monotonically to $x$.
		
		A correct output $d_s$ within $\mathsf T(n_s)$ steps would give $\abs{x-\operatorname{Re}d_s}\leq \abs{x-d_s}<2^{-n_s}$, since $x$ is real. This would imply $x\in E_s$, contrary to the construction. Every machine recurs infinitely often and $n_s>s$, proving the lower bound. This diagonal argument is the familiar source of arbitrarily hard computable reals; see also \cite{BY09}.
	\end{proof}
	
	\begin{proof}[\textbf{Proof of Theorem~\ref{thm:complexity}}]
		For non-computability, take the nondecreasing sequence given by Lemma~\ref{lem:slow}~(i). Then apply Theorem~\ref{thm:entire}~(i) or~(ii) to this sequence. For the deficiency, choose the interval inside $(0,1)$ and reflect the sequence to obtain a nonincreasing sequence with non-computable limit.
		
		For a prescribed time bound, use the real and monotone approximants from Lemma~\ref{lem:slow}~(ii), choosing the interval inside $(0,1)$ in the deficiency case. Apply the appropriate part of Theorem~\ref{thm:entire}, using the nonincreasing approximants for the deficiency. In each case, the invariants are exactly the computationally hard real.
	\end{proof}

	\section{Blaschke products}
	\label{sec:blaschke}
	We now prove Theorem~\ref{thm:blaschke}. The desired Blaschke product will be $B=CD$, where $C$ and $D$ are constructed in Subsections~\ref{sec:radial-zeros} and ~\ref{subsec:circularblocks}, respectively. The main analytic issue is to force derivative growth without cancellation. Effective convergence follows from explicit Blaschke-sum tails, in accordance with \cite[Theorem~4.6]{MCN08} and \cite[Theorem~4.1]{McNichollInner2008}.
	
	The following two inequalities will be needed in subsequent estimations. For each $p\in(0,1/2)$, we have
	\begin{equation}
		\sup_{0\leq u<1}\frac1{2\pi}
		\int_{-\pi}^{\pi}\!
		\Absbig{1-ue^{\I\theta}}^{-2p}\dd\theta
		\leq \frac1{1-2p}<+\infty.
		\label{eq:kernel}
	\end{equation}
	Indeed, since $1-u\leq\Absbig{1-ue^{\I\theta}}$, the triangle
	inequality gives
	$\Absbig{1-ue^{\I\theta}}
	\geq \frac12\Absbig{1-e^{\I\theta}}
	=\abs{\sin(\theta/2)}
	\geq \abs{\theta}/\pi$
	for all $0\leq u<1$ and $\theta\in[-\pi,\pi]$.
	This proves \eqref{eq:kernel}.
	
	For each $p>0$, each holomorphic function $h$ on $\D$,
	and each $r\in(0,1)$, Jensen's inequality gives
	\begin{equation}
		\begin{aligned}
			T(r,h)=m(r, h)&\leq \frac{1}{2p\pi}\int_{0}^{2\pi}\!\log \bigl(1+\Absbig{h\bigl(re^{\I\theta}\bigr)}^p\bigr)\dd \theta\\
			&\leq\frac1p\log\biggl(1+\frac1{2\pi}\int_0^{2\pi}\!\Absbig{h\bigl(re^{\I\theta}\bigr)}^p\dd\theta\biggr).
			\label{eq:Jensenp}
		\end{aligned}
	\end{equation}

	\subsection{Radial zeros with bounded derivative characteristic}\label{sec:radial-zeros}
	
	We first construct the factor $C$ which determines the boundary zero exponent of $B$. By placing all its zeros on a radius, we ensure that the characteristic function of $C'$ remains bounded. For $0<a<1$, the normalized Blaschke factor reduces to $b_a(z)=(a-z)/(1-az)$.
	
	\begin{prop}\label{prop:radialblaschkeproduct}
		Let $1/2\leq a_-\leq a_+<1$, and 
		$\{\alpha_j\}_{j=2}^{+\infty}$ be a sequence in $[a_-,a_+]$ converging to $\alpha$.
		Put
		\begin{equation}
			C(z)\=\prod_{j=2}^{+\infty}b_{a_j}(z)^{M_j},\quad\text{ where }a_j\=\frac{2^j-1}{2^j+1}\text{ and } 
			M_j\=2^{\lfloor j\alpha_j\rfloor}.
			\label{eq:radial}
		\end{equation}
		Then $C$ is a Blaschke product, $C(0)>0$,
		$\lambda_\partial(C)=\alpha$, and $\sup\{T(r,C'): 0<r<1\}<+\infty$.
		Moreover, for each $R\in(0,1)$ and each integer $N\geq2$,
		\begin{equation}\label{eq:Ctail}
			\norm{C-C_N}_R
			\leq\frac{2(1+R)}{1-R}
			\cdot\frac{2^{-(1-a_+)(N+1)}}{1-2^{-(1-a_+)}},\quad\text{ where }C_N\=\prod_{j=2}^N b_{a_j}^{M_j}.
		\end{equation}
	\end{prop}
	
	\begin{proof}
		For $0<a<1$, the identity $1-b_a(z)=(1-a)(1+z)/(1-az)$ gives
		\begin{equation*}
			\norm{1-b_a}_R\leq\frac{1+R}{1-R}(1-a)\quad \text{for all } 0<R<1.
		\end{equation*}
		Note that $1-a_j\leq2^{1-j}$ and $M_j\leq2^{ja_+}$ for each integer $j\geq 2$.
		Then for each pair $(L,N)$ of integers with $N<L$, we have
		\begin{equation}\label{eq:estimatefortailforC}
		\sum_{j=N+1}^{L}M_j(1-a_j)
		\leq2\sum_{j=N+1}^{L}2^{-(1-a_+)j}=\frac{2 \bigl(2^{-(1-a_+)(N+1)}-2^{-(1-a_+)(L+1)} \bigr)}{1-2^{-(1-a_+)}},
		\end{equation}
		and hence,
		\begin{equation*}
			\begin{aligned}
				\norm{C_L-C_N}_R
				&\leq\sum_{j=N+1}^L M_j\norm{1-b_{a_j}}_R
                \leq\frac{1+R}{1-R}\sum_{j=N+1}^LM_j(1-a_j)\\
				&\leq \frac{2(1+R)}{1-R} \cdot \frac{ 2^{-(1-a_+)(N+1)}-2^{-(1-a_+)(L+1)} }{1-2^{-(1-a_+)}} .
			\end{aligned}
		\end{equation*}
		Then letting $L\to+\infty$ proves
		\eqref{eq:Ctail}.
		For each integer $j\geq 2$, since $a_j\geq1/2$, we have $-\log a_j\leq2(1-a_j)$.
		Hence, by (\ref{eq:estimatefortailforC}), we obtain that $C$	is a Blaschke product and $C(0)=\exp\bigl(\sum_{j=2}^{+\infty}M_j\log a_j\bigr)>0$.
		
		For each integer $j\geq 2$, the bounds
		$2^{-j}\leq1-a_j\leq2^{1-j}$ and
		$2^{j\alpha_j-1}\leq M_j\leq2^{j\alpha_j}$ give
		\begin{equation*}
		2^{j(\alpha_j-s)-1}
		\leq M_j(1-a_j)^s
		\leq2^s2^{j(\alpha_j-s)}\quad\text{ for all }s>0\text{ and integers }j\ge 2.
		\end{equation*}
		Thus, the defining series for $\lambda_\partial(C)$ converges for $s>\alpha$ and diverges for $s<\alpha$. Hence, $\lambda_\partial(C)=\alpha$.
		
		To estimate the characteristic of $C'$, we use the fact that all the zeros of $C$ approach the same boundary point. Put $S\=\sum_{j=2}^{+\infty}M_j(1-a_j)<+\infty$.
		For all $a\in(0,1)$ and $z\in\D$, we have
		\begin{equation*}
		\abs{1-az}^2-a^2\abs{1-z}^2
		=(1-a)(1+a-2a\operatorname{Re}z)\geq0.
		\end{equation*}
		Differentiating $C_N$ and using $\abs{b_{a_j}}\leq1$ gives
		\begin{equation*}
		\abs{C_N'(z)}\leq \sum_{j=2}^NM_j\Absbig{b_{a_j}^{\prime}(z)}
		=\sum_{j=2}^N\frac{M_j(1-a_j^2)}{\abs{1-a_jz}^2}
		\leq\frac{8S}{\abs{1-z}^2}.
		\end{equation*}
		Local uniform convergence of $C_N$ implies local uniform
		convergence of its derivatives. Thus the same bound holds
		for $C'$. Combined with \eqref{eq:kernel}, this implies that for each $p\in(0,1/2)$,
		\begin{equation*}
		\sup_{0<r<1}\frac1{2\pi}
		\int_0^{2\pi}\! \Absbig{C'\bigl(re^{\I\theta}\bigr)}^p\dd\theta
		\leq\frac{(8S)^p}{1-2p}.
		\end{equation*}
		Then, \eqref{eq:Jensenp} implies $\sup\{T(r,C'):0<r<1\}<+\infty$.
		Moreover, $C'$ belongs to every Hardy space $H^p$, $0<p<1/2$. This is the radial case of the classical Stolz-angle result discussed in \cite[Theorem~2.3(a)]{GirelaPelaezVukotic2007}.
	\end{proof}
	
	\subsection{Circular blocks with prescribed derivative growth}
	\label{subsec:circularblocks}

    We now distribute the zeros over a sequence of circles so as to prescribe the growth of the derivative while keeping the boundary zero exponent equal to $\frac{1}{2}$.
	\begin{prop}\label{prop:circularblaschkeproduct}
		Let $0<b_-\leq b_+<1$, and $\{\beta_k\}_{k=2}^{+\infty}$ be a sequence in $[b_-,b_+]$ converging to $\beta$.
		For each integer $k\geq2$, set
		\begin{equation*}
		d_k\=2^{2^k},\quad
		A_k\=2^{2^{\lfloor k\beta_k\rfloor}},\quad
		\eta_k\=A_k/d_k,\quad\text{ and }\quad
		s_k\=1-\eta_k.
		\end{equation*}
		Define $D(z)\=\prod_{k=2}^{+\infty}\Phi_k(z)$, where $\Phi_k(z)\=b_{s_k}\bigl(z^{d_k}\bigr)$.
		Then $D$ is a Blaschke product, $D(0)>0$, and
		$\lambda_\partial(D)=1/2$.
		Moreover, for each $R\in(0,1)$ and each integer $N\geq2$,
		\begin{equation}\label{eq:Dtail}
			\norm{D-D_N}_R\leq\frac{1+R}{1-R}\,2^{-N},
			\quad\text{ where }D_N\=\prod_{k=2}^N\Phi_k.
		\end{equation}
	\end{prop}
	
	\begin{proof}
		Fix an integer $k\geq 2$. 
		Since $0<\beta_k<1$, we have
		$0\leq\lfloor k\beta_k\rfloor\leq k-1$.
		Thus, $2\leq A_k\leq\sqrt{d_k}$ and
		$0<\eta_k\leq2^{-2^{k-1}}\leq2^{-k}\leq1/4$.
		Write $\varrho_k\=s_k^{1/d_k}$. 
		Then $\Phi_k$ is a finite Blaschke product with $d_k$ simple zeros of modulus $\varrho_k$.
		Note that $\eta_k=1-\varrho_k^{d_k}=(1-\varrho_k)\sum_{\ell=0}^{d_k-1}\varrho_k^\ell$
		and $d_ks_k\leq\sum_{\ell=0}^{d_k-1}\varrho_k^\ell\leq d_k$
		give $\eta_k\leq d_k(1-\varrho_k)\leq 2\eta_k$.
		Hence, we obtain $\sum_{k=2}^{+\infty}d_k(1-\varrho_k)
		\leq2\sum_{k=2}^{+\infty}\eta_k<+\infty$.
		Hence $D$ is a Blaschke product with exactly these zeros,
		counted with multiplicity. 
		Also, we have $-\log s_k\leq2\eta_k$ for each integer $k\ge 2$, so
		$D(0)=\exp\bigl(\sum_{k=2}^{+\infty}\log s_k\bigr)>0$.
		
		Now we fix $R\in(0,1)$ and prove (\ref{eq:Dtail}). 
		Then for each integer $k\geq 2$,
		\begin{equation*}
		\norm{1-\Phi_k}_R
		=\eta_k\Normbigg{\frac{1+z^{d_k}}{1-s_kz^{d_k}}}_R
		\leq\frac{1+R}{1-R}\,\eta_k.
		\end{equation*}
		Moreover, since $\norm{\Phi_k}_R\leq 1$ for each integer $k\ge 2$, we have $\norm{D_N}_R\leq 1$ for each integer $N\ge 2$. 
		Thus, telescoping finite products proves that for each pair $(L,N)$ of integers with $N<L$, 
		\begin{equation*}
			\norm{D_L-D_N}_R=\Normbigg{\sum_{j=N+1}^LD_{j-1}(\Phi_j-1)}_R\leq\sum_{j=N+1}^L\norm{\Phi_j-1}_R\leq\frac{1+R}{1-R}\sum_{j=N+1}^L\eta_{j}.
		\end{equation*}
		Hence, since $\eta_k\leq 2^{-k}$ for each integer $k\ge 2$, letting $L\to+\infty$ gives (\ref{eq:Dtail}). 
		
		Finally, we prove $\lambda_\partial(D)=1/2$. 
		By definitions, we have $\log A_k=2^{\lfloor k\beta_k\rfloor}\log2$
		and $\log d_k=2^k\log2$ for each integer $k\geq 2$. 
		Thus, $\log A_k=o(\log d_k)$ as $k\to +\infty$.
		The defining series for $\lambda_\partial(D)$ satisfies
		\begin{equation*}
		\sum_{a}(1-\abs{a})^s
		=\sum_{k=2}^{+\infty}d_k(1-\varrho_k)^s
		\asymp_s\sum_{k=2}^{+\infty}A_k^sd_k^{1-2s}\quad\text{ for each }s>0,
		\end{equation*}
		where the first sum ranges over all zeros $a$ of $D$, counted with multiplicity.
		If $s>1/2$, then $\log A_k=o(\log d_k)$ implies
		$A_k^s\leq d_k^{s-1/2}$ for all sufficiently large $k\in\N$.
		Since $d_k\geq2^k$ for each integer $k\geq 2$, the defining series converges.
		If $0<s<1/2$, then $A_k^sd_k^{1-2s}$ tends to $+\infty$ as $k\to+\infty$, hence the defining series diverges.
		Therefore, $\lambda_\partial(D)=1/2$.
		\end{proof}
		
		\begin{prop}\label{prop:circularderivativegrowth}
		For the Blaschke product $D$ defined in Proposition~\ref{prop:circularblaschkeproduct},
		\begin{equation}\label{eq:Dgrowth}
			\lim_{r\uparrow1}\frac{\log T(r,D')}{\log t(r)}=\beta.
		\end{equation}
		\end{prop}
		
		\begin{proof}
		First, we consider the upper bound of $T(r,D^{\prime})$. 
		Fix $p\in(0,1/2)$ and $r\in(0,1)$.
		Then by applying (\ref{eq:kernel}) to $u\=s_kr^{d_k}$, we have 
		\begin{align}\label{eq:upperboundofintphikprime}
			\frac1{2\pi}\int_0^{2\pi} \!
			\Absbig{\Phi_k'\bigl(re^{\I\theta}\bigr)}^p\dd\theta
			&=A_k^p(1+s_k)^pr^{p(d_k-1)}\cdot\frac{1}{2\pi}\int_0^{2\pi} \!
			\Absbig{1-s_kr^{d_k}e^{\I d_k\theta}}^{-2p}\dd\theta \notag\\
			&=A_k^p(1+s_k)^pr^{p(d_k-1)}\cdot\frac{1}{2\pi}\int_0^{2\pi} \!
			\Absbig{1-s_kr^{d_k}e^{\I \theta}}^{-2p}\dd\theta \notag\\
			&\leq2^p(1-2p)^{-1}A_k^pr^{p(d_k-1)}.
		\end{align}
		Now we fix an integer $N\ge 2$. Since $\abs{\Phi_k}\leq1$ on $\D$ for each integer $k\ge 2$, differentiating the finite product $D_N$ therefore yields
		$\abs{D_N^\prime}\leq\sum_{k=2}^N\abs{\Phi_k'}$. 
		Hence, by (\ref{eq:Jensenp}), and the subadditivity of $t\mapsto t^p$ on $[0,+\infty)$, we have 	
		\begin{equation*}
			\begin{aligned}
			T(r,D_N^{\prime})
			&\leq\frac{1}{p}\log\biggl(
			1+\frac{1}{2\pi}\int_0^{2\pi}\! \Absbig{D_N^{\prime}\bigl(re^{\I\theta}\bigr)}^p\dd\theta\biggr)\\
			&\leq\frac{1}{p}\log\biggl(
			1+\frac{1}{2\pi}\sum_{k=2}^N\int_0^{2\pi}\! \Absbig{\Phi_k^{\prime}\bigl(re^{\I\theta}\bigr)}^p\dd\theta\biggr).
			\end{aligned}
		\end{equation*}
		By \eqref{eq:Dtail}, $D_N\to D$ locally uniformly,
		and hence $D_N'\to D'$ locally uniformly. 
		Hence, by Fatou's lemma and (\ref{eq:upperboundofintphikprime}), we obtain that  
		\begin{equation}\label{eq:Dmeanbound}
			T(r,D')\leq\frac1p\log\biggl(
			1+\frac{2^p}{1-2p}
			\sum_{k=2}^{+\infty}A_k^pr^{p(d_k-1)}\biggr).
		\end{equation}
		
		Now we prove that $T(r,D^{\prime})=\bigO_{\varepsilon}\bigl(t(r)^{\beta+\varepsilon}\bigr)$ as $r\uparrow 1$. 
		Fix $\varepsilon>0$ and $r\in[1-1/d_2,1)$.
		Then by definitions and $\beta_k\to\beta$, there is
		$c_\varepsilon>0$ such that $\log A_k\leq c_\varepsilon(\log d_k)^{\beta+\varepsilon}$
		for each integer $k\geq2$.
		Let $K\geq2$ be an integer with $d_K\leq(1-r)^{-1}<d_{K+1}$.
		Then for each integer $k\in[2,K+1]$, we have $\log d_k\leq2t(r)$, so
		\begin{equation}\label{eq:sumunderK}
			\sum_{k=2}^{K+1}A_k^pr^{p(d_k-1)}
		\leq K\exp\bigl(
		pc_\varepsilon(2t(r))^{\beta+\varepsilon}\bigr).
		\end{equation}
		If $k\geq K+2$, then
		$\sqrt{d_k}\geq d_{K+1}>(1-r)^{-1}$.
		Then by $r\geq1/2$, $A_k\leq\sqrt{d_k}$, and $\log r\leq-(1-r)$, we obtain
		$
		A_k^pr^{p(d_k-1)}
		\leq2^pd_k^{p/2}e^{-p(1-r)d_k}
		\leq2^pd_k^{p/2}e^{-p\sqrt{d_k}}.
		$
		Note that for $x=\sqrt{d_k}\geq4$, $\log x\leq x/2$. 
		Then we have 
		\begin{equation*}
		\sum_{k=K+2}^{+\infty}A_k^pr^{p(d_k-1)}
		\leq 2^p \sum_{k=K+2}^{+\infty}d_k^{p/2}e^{-p\sqrt{d_k}}
		\leq 2^p \sum_{k=K+2}^{+\infty}e^{-p\sqrt{d_k}/2}
		\leq 2^p\sum_{k\in\N}e^{-pk/2}.
		\end{equation*}
		Moreover, $2^K\log2\leq t(r)$ implies $K=\bigO(\log t(r))$.
		Thus, we have $\log K=\bigO(\log\log t(r))$.
		Combined with (\ref{eq:Dmeanbound}) and (\ref{eq:sumunderK}), this implies that		
		\begin{equation}\label{eq:Dupperbound}
			T(r,D')=\bigO_\varepsilon\bigl(t(r)^{\beta+\varepsilon}\bigr)
			\quad\text{ as }r\uparrow1.
		\end{equation}
			
		To consider the lower bound of $T(r,D^{\prime})$, we shall make use of the following observation concerning the logarithmic derivative of a single block.
		\begin{claim}\label{clm:singleblockbounds}
			Let $d\in\N$ and $0<s<1$, and define
			$\Phi(z)\=b_s\bigl(z^d\bigr)$.
			For each $z\in\D$ with $\abs{z}^d\geq(1+s)/2$, we have
			\begin{equation*}
			\abs{\Phi(z)}\geq\frac13
			\quad\text{ and }\quad
			\operatorname{Re}\frac{z\Phi'(z)}{\Phi(z)}
			\geq\frac{d(1-s)}4.
			\end{equation*}
		\end{claim}
		
		\begin{proof}[Proof of the Claim]
			Put $w\=z^d$ and $v\=\abs{w}$. 
			Then $1>v\geq(1+s)/2>s$.
			Since $v-\operatorname{Re}w\geq0$ and
			$(1-sv)^2-(v-s)^2=\bigl(1-s^2\bigr)\bigl(1-v^2\bigr)>0$, we obtain
			\begin{equation*}
			\abs{\Phi(z)}^2
			=
			\frac{(v-s)^2+2s(v-\operatorname{Re}w)}
			{(1-sv)^2+2s(v-\operatorname{Re}w)}
			\geq (b_s(v))^2.
			\end{equation*}
			The function $v\mapsto(v-s)/(1-sv)$ is increasing. Hence by $v\ge (1+s)/2$, we have
			\begin{equation*}
			\abs{\Phi(z)}
			\geq\frac{v-s}{1-sv}
			\geq
			\frac{(1+s)/2-s}{1-s(1+s)/2}
			=\frac1{2+s}\geq\frac13.
			\end{equation*}
			Moreover, it is not hard to derive from logarithmic differentiation that 
			\begin{equation*}
			z\Phi'(z)/\Phi(z)=d\bigl((1-s/w)^{-1}+(1-sw)^{-1}-1\bigr).
			\end{equation*}
			Note that for each $\xi\in\D$, $\operatorname{Re}\bigl((1-\xi)^{-1}\bigr)
			=1/2+\bigl(1-\abs{\xi}^2\bigr)\big/\bigl(2\abs{1-\xi}^2\bigr)$.
			Then it follows from $\abs{s/w}=s/v<1$ and $\abs{sw}=sv<1$ that
			\begin{equation*}
			\begin{aligned}
				\operatorname{Re}\frac{z\Phi'(z)}{\Phi(z)}
				&=
				\frac d2\biggl(
				\frac{1-s^2/v^2}{\abs{1-s/w}^2}
				+
				\frac{1-s^2v^2}{\abs{1-sw}^2}
				\biggr)\\
				&\geq
				\frac d2\frac{1-s^2v^2}{(1+sv)^2}
				=
				\frac d2\frac{1-sv}{1+sv}
				\geq\frac{d(1-s)}4.
			\end{aligned}
			\end{equation*}
			Here the first inequality uses the positivity of the first
			fraction and $\abs{1-sw}\leq1+sv$, and the last inequality uses
			$1-sv\geq1-s$ and $1+sv\leq2$.
		\end{proof} 
		
		We now choose a sequence of radii so that the preceding claim can be applied simultaneously to the first $k-1$ blocks on the circle $\abs{z}=r_k$. For each integer $k\geq2$, set 
		\begin{equation*}
			r_k\=(1-\eta_k/2)^{1/d_k},\quad 
			D_k\=\prod_{j=2}^k\Phi_j,\quad\text{ and }\quad
			Q_k\=\prod_{j=k+1}^{+\infty}\Phi_j.
		\end{equation*}
		Then the defining bounds $2\leq A_j\leq\sqrt{d_j}$ and
		$d_{j+1}=d_j^2$ imply $\eta_{j+1}\leq d_j^{-1}<2d_j^{-1}\leq\eta_j$
		and hence, $r_{j+1}>(1-\eta_j/2)^{1/d_{j+1}}>r_j$ for each integer $j\geq2$.
		
		Fix an integer $k\ge 2$ and $z\in\C$ with $\abs{z}=r_k$. 
		Then for each integer $2\leq j\leq k$, the monotonicity of the radii gives
		$r_k^{d_j}\geq r_j^{d_j}=(1+s_j)/2$.		
		The claim, applied with $d\=d_j$ and $s\=s_j$, therefore gives
		$\abs{\Phi_j(z)}\geq1/3$ and $\operatorname{Re}(z\Phi_j'(z)/\Phi_j(z))\geq A_j/4$ for each integer $2\leq j\leq k$.
		Thus, we have
		\begin{equation*}
		\abs{D_k(z)}\geq 3^{-k} \quad\text{ and }\quad
		\operatorname{Re}\frac{zD_k'(z)}{D_k(z)}
		=\sum_{j=2}^k
		\operatorname{Re}\frac{z\Phi_j'(z)}{\Phi_j(z)}
		\geq\frac14\sum_{j=2}^kA_j\geq\frac{A_k}{4}.
		\end{equation*}
		Combined with $r_k<1$, this implies that
		\begin{equation}\label{eq:Dinitiallowerbound}
			\abs{D_k'(z)}
			=\frac{\abs{D_k(z)}}{r_k}
			\Absbigg{\frac{zD_k'(z)}{D_k(z)}}
			\geq\frac{3^{-k}A_k}{4}.
		\end{equation}

        To extend the preceding lower bound to the infinite product $D=D_kQ_k$, we need to control the contribution of the remaining blocks. To this end, we estimate $\norm{Q_k-1}_{r_k}$ and $\Normbig{Q_k'}_{r_k}$ for each fixed integer $k\geq 2$. Indeed, the definition of $r_k$ gives
		\begin{equation}\label{eq:comparisonradiusdecay}
			r_k^{d_{k+1}}
			=\bigl(1-2^{-1}\eta_k\bigr)^{d_k}
			\leq e^{-A_k/2}\leq e^{-1}<2^{-1}.
		\end{equation}
		Then for each integer $j>k$, since $r_k^{d_j}\leq r_k^{d_{k+1}}<2^{-1}$, we have 
		\begin{equation*}
			\norm{1-\Phi_j}_{r_k}=\Normbigg{\eta_j\frac{1+z^{d_j}}{1-s_jz^{d_j}}}_{r_k}\leq\eta_j\frac{1+r_k^{d_j}}{1-s_jr_k^{d_j}}\leq3\eta_j.
		\end{equation*}
		Define $Q_{k,N}\=\prod_{j=k+1}^N\Phi_j$ for each integer $N>k$. Then by (\ref{eq:Dtail}), $Q_{k,N}$ converges locally uniformly to $Q_k$ as $N\to+\infty$. 
		Note that $\norm{\Phi_j}_{r_k}\leq 1$ for each integer $j>k$.
		Thus, for each integer $N>k$, we have
		\begin{equation*}
		\norm{Q_{k,N}-1}_{r_k}\leq\sum_{j=k+1}^{N}
		\biggl(\prod_{\ell=k+1}^{j-1}\norm{\Phi_\ell}_{r_k}\biggr)\norm{\Phi_j-1}_{r_k}
        \leq 3\sum_{j=k+1}^{N}\eta_{j}
        \leq 3\cdot 2^{-k}.
		\end{equation*}
		Due to the uniform convergence, the same estimate holds for $Q_k$, namely,
		\begin{equation}\label{eq:upperboundofQ-1onrk}
			\norm{Q_k-1}_{r_k}\leq 3\cdot 2^{-k}\quad\text{ for each integer }k\ge 2.
		\end{equation}
		
		To estimate the derivative of the product $Q_k$, we use the fact that $d_{k+1}\mid d_j$ for every integer $j>k$.
		Then we have
		\begin{equation*}
		Q_k(z)=H_k\bigl(z^{d_{k+1}}\bigr),
        \quad\text{ where }H_k(w)\=\prod_{j=k+1}^{+\infty}b_{s_j}\bigl(w^{d_j/d_{k+1}}\bigr).
		\end{equation*}
		Cauchy's estimate gives $\norm{H_k'}_{1/2}\leq2$.
		Together with \eqref{eq:comparisonradiusdecay} and
		$r_k\geq1-\eta_k/2\geq7/8$, this implies
		\begin{equation*}
			\norm{Q_k'}_{r_k}
			=d_{k+1}\Normbig{z^{d_{k+1}-1}H_k'\bigl(z^{d_{k+1}}\bigr)}_{r_k}
			\leq2d_{k+1}r_k^{d_{k+1}-1}
			\leq3d_{k+1}e^{-A_k/2}.
		\end{equation*}
		Hence, since $\log A_k\geq(\log2)2^{kb_--1}$ and
		$\log\log d_{k+1}=\bigO(k)$, we have
		\begin{equation}\label{eq:upperboundo}
			\norm{Q_k^{\prime}}_{r_k}=o\bigl(3^{-k}A_k\bigr)\quad\text{ as }k\to+\infty.
		\end{equation}
		
		Finally, we consider $T(r_k,D^{\prime})$. Since for each integer $k\ge 2$, $D'=D_k'Q_k+D_kQ_k'$ and $\abs{D_k}\leq1$, 
		\eqref{eq:Dinitiallowerbound}, (\ref{eq:upperboundofQ-1onrk}), and (\ref{eq:upperboundo}) give	for all sufficiently large integers $k$,
		\begin{equation*}
		\min_{\abs{z}=r_k}\abs{D'(z)}
		\geq\frac{3^{-k}A_k}{4}\bigl(1-3\cdot2^{-k}\bigr)
		-\norm{Q_k'}_{r_k}
		\geq\frac{3^{-k}A_k}{16}.
		\end{equation*}
		Hence, for sufficiently large integers $k$, we have
		\begin{equation}\label{eq:Dlowerbound}
			\begin{aligned}
			T(r_k,D')&=m(r_k,D')
			=\frac1{2\pi}\int_0^{2\pi}\!
			{\log^+}\Absbig{D'\bigl(r_ke^{\I\theta}\bigr)} \dd\theta\\
			&\geq\log A_k-k\log3-\log16>1.
			\end{aligned}
		\end{equation}
		
		Then, for each integer $k\geq 2$, the identity
		$\eta_k/2=(1-r_k)\sum_{\ell=0}^{d_k-1}r_k^\ell$
		and the bound $r_k^{d_k}\geq7/8$ give $\frac{A_k}{2d_k^2}\leq1-r_k\leq\frac{A_k}{d_k^2}.$
		Since $\{r_k\}_{k=2}^{+\infty}$ is increasing,
		these bounds imply $r_k\uparrow1$ as $k\to+\infty$ and
		$\frac32\log d_k\leq t(r_k)\leq2\log d_k$ for each integer $k\ge 2$.
		Thus,
		\begin{equation}\label{eq:comparisonradiuslogscale}
			\log t(r_k)=k\log2+\bigO(1)\quad\text{ as }k\to+\infty.
		\end{equation}
		Also, by the definition of $A_k$, we have
		\begin{equation}\label{eq:lowerloglogA}
			\log\log A_k=k\beta_k\log2+\bigO(1)\quad\text{ as }k\to+\infty.
		\end{equation}
		For each sufficiently large integer $k$, and
		each $r\in[r_k,r_{k+1})$, the monotonicity of $T(r,D')$ and $t(r)$, and \eqref{eq:Dlowerbound}
		therefore give
		\begin{equation*}
			\frac{\log T(r,D')}{\log t(r)}
			\geq
			\frac{\log(\log A_k-k\log3-\log16)}
			{\log t(r_{k+1})}
			=\frac{k\beta_k\log2+\bigO(1)}
			{(k+1)\log2+\bigO(1)},
		\end{equation*}
		where the equality uses \eqref{eq:comparisonradiuslogscale},
		\eqref{eq:lowerloglogA}, and $k=o(\log A_k)$. 
		Hence, by $\beta_k\to\beta$ as $k\to+\infty$, we obtain that
		$\liminf_{r\uparrow1}\frac{\log T(r,D')}{\log t(r)}\geq\beta$.
		Moreover, \eqref{eq:Dupperbound} gives the corresponding upper limit at most $\beta+\varepsilon$ for every $\varepsilon>0$.
		Letting $\varepsilon\downarrow0$ completes the proof.
		\end{proof}
		
		\subsection{Completion of the construction}
		\label{subsec:combiningblaschkeproducts}

        We now combine the two Blaschke products constructed above. The main point is to show that multiplication by $C$ does not affect the logarithmic order of the derivative.
		\begin{proof}[\textbf{Proof of Theorem~C}]
		Take $C$ as in Proposition~\ref{prop:radialblaschkeproduct} and $D$ as in
		Proposition~\ref{prop:circularblaschkeproduct}, and set $B\=CD$.
		Their zeros combine with multiplicity, so
		$\lambda_\partial(B)
        =\max\{\lambda_\partial(C),\,\lambda_\partial(D)\}
        =\max\{\alpha,\,1/2\}=\alpha$.
		
		Since $\abs{C},\,\abs{D}\leq1$, we have $T(r,C)=T(r,D)=0$.
		Jensen's formula and $C(0)>0$ give
		$\frac1{2\pi}\int_0^{2\pi} \!
		\log\Absbig{C\bigl(re^{\I\theta}\bigr)}\dd\theta
		=\log C(0)+N(r,1/C)$.
		Also,
		$m(r,1/C)=-\frac{1}{2\pi}\int_0^{2\pi}\!
		\log\Absbig{C\bigl(re^{\I\theta}\bigr)}\dd\theta$.
		Then
		$T(r,1/C)=-\log C(0)$ for each $r\in(0,1)$.
		
		The standard characteristic inequalities applied to
		$B'=CD'+C'D$ give
		$T(r,B')\leq T(r,D')+T(r,C')+\log2$.
		Applying them to $D'=(B'-C'D)/C$ gives
		$T(r,D')\leq T(r,B')+T(r,C')+T(r,1/C)+\log2$.
		By Proposition~\ref{prop:radialblaschkeproduct},
		$\sup_{0<r<1}T(r,C')<+\infty$, and hence
		$T(r,B')=T(r,D')+\bigO(1)$.
		Since $\beta>0$, Proposition~\ref{prop:circularderivativegrowth}
		implies $T(r,D')\to+\infty$ as $r\uparrow 1$. 
		Thus, $\log T(r,B')-\log T(r,D')\to0$ as $r\uparrow 1$.
		Proposition~\ref{prop:circularderivativegrowth} now proves
		the prescribed limit for $B'$.
		
		It remains to prove that $B$ is computable. Given rational $0<r<1$ and $n\in\N$, choose an integer $N\geq2$ from \eqref{eq:Ctail} and \eqref{eq:Dtail} so that, with $B_N=C_ND_N$,
		\begin{equation*}
			\norm{B-B_N}_r
			\leq\norm{C-C_N}_r+\norm{D-D_N}_r<2^{-n-1}.
		\end{equation*}
		Here $C_N,\,D_N,\,D$ have modulus at most $1$ on $\D$. Hence $\abs{B_N}\leq1$, and its Taylor coefficients have modulus at most $1$. Its degree-$L$ Taylor polynomial $Q$ therefore satisfies $\norm{B_N-Q}_r\leq r^{L+1}\big/(1-r)$. Choose $L$ so that this is less than $2^{-n-1}$. The coefficients of $Q$ are computed exactly by rational arithmetic, since $B_N$ is a rational function with rational coefficients. Thus $\norm{B-Q}_r<2^{-n}$, proving that $B$ is computable uniformly from the two input sequences and the stated rational bounds.

		\end{proof}

	\subsection{Sharpness of the threshold}
	The following consequence of standard derivative estimates explains the endpoint $1/2$ in
	Theorem~\ref{thm:blaschke}. Some stronger Hardy-space criteria are surveyed in
	\cite[Section~3]{GirelaPelaezVukotic2007}.
	
	\begin{prop}
		\label{prop:threshold}
		If a Blaschke product $B$ satisfies $\lambda_\partial(B)<1/2$, then $T(r,B')=\bigO(1)$ and $\rho_{\log}(B')=0$.
	\end{prop}

    \begin{proof}
	Write $B(z)=\zeta z^m\prod_{j=1}^{+\infty}b_{a_j}(z)$ with $a_j\in\D\smallsetminus\{0\}$, and define
	$B_N(z)\=\zeta z^m\prod_{j=1}^{N}b_{a_j}(z)$ for each $N\in\N$.
	Choose $p\in\R$ with $\lambda_\partial(B)<p<1/2$, so that
	$S_p\=\sum_{j=1}^{+\infty}(1-\abs{a_j})^p<+\infty$.
	Differentiation and~\eqref{eq:kernel} give, for each $0<r<1$,
	\begin{equation*}
	\begin{aligned}
		\frac1{2\pi}\int_0^{2\pi}\!\Absbig{b_{a_j}'\bigl(re^{\I\theta}\bigr)}^p\dd\theta
		&=\bigl(1-\abs{a_j}^2\bigr)^p\frac1{2\pi}\int_0^{2\pi}\!\Absbig{1-\overline{a_j}re^{\I\theta}}^{-2p}\dd\theta\\
		&\leq \frac{\bigl(1-\abs{a_j}^2\bigr)^p}{1-2p}\leq \frac{2^p}{1-2p}(1-\abs{a_j})^p.
	\end{aligned}
	\end{equation*}
	Then, the inequality $(x+y)^p\leq x^p+y^p$ for $x,\,y\geq0$ yields
	\begin{equation*}
	\begin{aligned}
		\frac1{2\pi}\int_0^{2\pi}\!\Absbig{B_N'\bigl(re^{\I\theta}\bigr)}^p\dd\theta
		&\leq \frac1{2\pi}\int_0^{2\pi}\! \biggl(m+\sum_{j=1}^{N}\Absbig{b_{a_j}'\bigl(re^{\I\theta}\bigr)}\biggr)^p\dd\theta\\
		&\leq m^p+\sum_{j=1}^{N}\frac1{2\pi}\int_0^{2\pi}\!\Absbig{b_{a_j}'\bigl(re^{\I\theta}\bigr)}^p\dd\theta\\
		&\leq m^p+\frac{2^p}{1-2p}S_p\eqqcolon M_p,
	\end{aligned}
	\end{equation*}
	for each $N\in\N$ and each $0<r<1$.
	Since the derivatives $B_N'$ converge to $B'$ uniformly on every compact subset of $\D$, Fatou's lemma gives, for each $0<r<1$,
	\begin{equation*}
		\frac1{2\pi}\int_0^{2\pi}\!\Absbig{B'\bigl(re^{\I\theta}\bigr)}^p\dd\theta
		\leq\liminf_{N\to+\infty}\frac1{2\pi}\int_0^{2\pi}\!\Absbig{B_N'\bigl(re^{\I\theta}\bigr)}^p\dd\theta
		\leq M_p.
	\end{equation*}
	Inequality ~\eqref{eq:Jensenp} now gives $T(r,B')\leq \frac{1}{p}\log(1+M_p)$.
	Hence $T(r,B')=\bigO(1)$ and $\rho_{\log}(B')=0$.
\end{proof}

	\section{A meromorphic companion on the plane}
	\label{sec:meromorphic}

    Under the inverse Cayley transform, the radial zeros in Subsection~\ref{sec:radial-zeros} correspond to the points $2^{j}$ on the positive real axis. This observation suggests constructing a meromorphic function with zeros at $2^j$ and poles at $-2^j$, with the same multiplicities.
	\begin{proof}[\textbf{Proof of Theorem~\ref{thm:meromorphic}}] 
		Define
		\begin{equation*}
			P(w)\=\prod_{j=2}^{+\infty}\biggl(1-\frac{w}{R_j}\biggr)^{M_j} \quad\text{ and }\quad
			F(w)\=\frac{P(w)}{P(-w)},
		\end{equation*}
		where $R_j\=2^j$ and $M_j\=2^{\lfloor j\alpha_j\rfloor}$. For each integer $N\geq 2$, let $P_N(w)\=\prod_{j=2}^{N}\Bigl(1-\frac{w}{R_j}\bigr)^{M_j}$. Since $\alpha_j\leq b<1$ for each integer $j\ge 2$, we have
		\begin{equation}
			\sum_{j=N+1}^{+\infty}\frac{M_j}{R_j}=\sum_{j=N+1}^{+\infty}2^{\lfloor j\alpha_j\rfloor-j}\leq\sum_{j=N+1}^{+\infty}2^{-(1-b)j}.
			\label{eq:planetail}
		\end{equation}
		For each $R>0$ and each pair $(N,L)$ of integers with $L>N$, the inequality $\Absbig{\prod_{\nu=1}^{m}(1+u_\nu)-1}\leq\exp\bigl(\sum_{\nu=1}^{m}\abs{u_\nu}\bigr)-1$ and \eqref{eq:planetail} yield 
		\begin{equation*}
			\norm{P_L-P_N}_R
			\leq\exp\biggl(R\sum_{j=2}^{+\infty}2^{-(1-b)j}\biggr)\biggl(\exp\biggl(R\sum_{j=N+1}^{+\infty}2^{-(1-b)j}\biggr)-1\biggr).
		\end{equation*}
		The right-hand side tends effectively to zero as $N\to+\infty$. Hence the computable polynomials $P_N$ converge effectively and uniformly on every compact disk, so $P$ is a computable entire function. 
		
		On any disk $\abs{w}<R$, choose $N$ with $R<R_{N+1}$. The finite tail products are zero-free on this disk and equal $1$ at $0$. By Hurwitz's theorem, their limit is zero-free there. Thus the zeros of $P$ are exactly $\{R_j:j\in\N\smallsetminus\{1\}\}$.
		Thus, $P(w)$ and $P(-w)$ have no common zeros. Given an oracle of $w$, approximation
		of both values eventually certifies a positive lower bound for their maximum modulus. The point $[P(w):P(-w)]$, which represents $F(w)$ in homogeneous coordinates on the Riemann sphere, can then be approximated effectively in the chordal metric, including at poles. This proves that $F$ is a computable meromorphic function.
		
		Next, we prove $\log T(R,F)/\log R\to\alpha$ as $R\to+\infty$. 
		Indeed, since $P(0)=1$, the First Main Theorem gives $T(R, P)=T(R, 1/P)$. Then
		\begin{equation}
			\sum_{j\in\N\smallsetminus\{1\}:\substack{R_j<R}}M_j\log\frac R{R_j}
			\leq T(R,F)\leq2T(R,P)
			\leq2\sum_{j=2}^{+\infty}M_j\log\biggl(1+ \frac{R}{R_j}\biggr).
			\label{eq:planebounds}
		\end{equation}
		Fix $0<\varepsilon<\min\{\alpha,(1-\alpha)/2\}$.
		Since $\alpha_j\to\alpha$, there exists $J_\varepsilon\geq2$
		such that 
		\begin{equation}\label{eq:boundofMjforsufficientlargej}
			2^{j(\alpha-\varepsilon)-1}\leq M_j
			\leq2^{j(\alpha+\varepsilon)}\quad\text{ for each integer }j\geq J_\varepsilon.
		\end{equation}
		Consider $R\geq2^{J_\varepsilon+1}$, and take $K\=\lfloor\log_2 R\rfloor$.
		Then we have $R_{K-1}<R$ and $K-1\geq 2$. 
		Hence, by \eqref{eq:planebounds} and \eqref{eq:boundofMjforsufficientlargej}, we have
		\begin{equation}\label{eq:lowerboundofTRF}
			T(R,F)
			\geq M_{K-1}\log\frac{R}{2^{K-1}}
			\geq2^{(K-1)(\alpha-\varepsilon)-1}\log 2\geq \frac{1}{2^{1+2\alpha}} R^{\alpha-\varepsilon}\log 2.
		\end{equation}
		
		On the other hand, put $p\=\alpha+2\varepsilon\in(0,1)$.
		Then by (\ref{eq:boundofMjforsufficientlargej}), we have $C_\varepsilon\=\sum_{j=2}^{+\infty}M_j2^{-jp}$
		is finite and independent of $R$.
		Then since $\log(1+x)\leq x^p/p$ for each $x\geq0$, by \eqref{eq:planebounds}, we have 
		\begin{equation*}
		\begin{aligned}
			T(R,F)
			\leq2\sum_{j=2}^{+\infty}M_j\log\biggl(1+\frac{R}{R_j}\biggr)\leq\frac{2R^p}{p}
			\sum_{j=2}^{+\infty}M_j2^{-jp}
			=\frac{2C_\varepsilon}{p}R^{\alpha+2\varepsilon}.
		\end{aligned}
		\end{equation*}
		Combining this with (\ref{eq:lowerboundofTRF}) and letting
		$\varepsilon\downarrow0$ give
		$\log T(R,F)/\log R\to\alpha$ as $R\to+\infty$.
		
		Finally, we show that there exists a computable Blaschke product $C$ such that $F=C\circ\psi$ on the right half-plane. 
		Set 
		\begin{equation*}
			C(z)\=\prod_{j=2}^{+\infty}b_{a_j}(z)^{M_j},\quad\text{ where }a_j\=\frac{R_j-1}{R_j+1}.
		\end{equation*}
		By \eqref{eq:planetail}, we have $\sum_{j=2}^{+\infty}M_j(1-a_j)<+\infty$, and hence $C(z)$ is a Blaschke product.
		Moreover, for each $r\in(0,1)$, the Blaschke factors have modulus at most $1$ on $\abs{z}\leq r$. Since $\abs{1-uv}\leq \abs{1-u}+\abs{1-v}$ for $u,\, v\in\D$ and $\AbsBig{1-\frac{a_j-z}{1-a_jz}}\le \frac{2(1+r)}{(1-r)R_j}$, we obtain for each integer $N\geq2$,
		\begin{equation*}
			\Normbigg{C(z)-\prod_{j=2}^{N}\Bigl(\frac{a_j-z}{1-a_jz}\Bigr)^{M_j}}_{r}\leq \frac{2(1+r)}{1-r}\sum_{j>N}\frac{M_j}{R_j}.
		\end{equation*}
		Inequality \eqref{eq:planetail} therefore gives effective uniform convergence on compact subsets of the unit disk. Then, direct substitution yields
		\begin{equation*}
			\frac{a_j-\psi(w)}{1-a_j\psi(w)}=\frac{1-w/R_j}{1+w/R_j},
		\end{equation*}
		so $F=C\circ\psi$ on the right half-plane.
	\end{proof}


\begin{thebibliography}{KMRZ15}

          \bibitem[Br18]{Brattka2018}
\textsc{Brattka, V.},
A Galois connection between Turing jumps and limits.
\textit{Logical Methods in Computer Science}
\textbf{14} (2018), no.~3, article~13, 1--37.
		
		\bibitem[BHW08]{Tutor}
		\textsc{Brattka,~V.}, \textsc{Hertling,~P.}, and \textsc{Weihrauch,~K.},
		A tutorial on computable analysis, in
		\textit{New Computational Paradigms: Changing Conceptions of What is Computable}
		(S.B.~Cooper, B.~L\"owe, and A.~Sorbi, eds.),
		Springer, New York, 2008, pp.~425--491.
		
		\bibitem[BY06]{BravermanYampolsky2006}
		\textsc{Braverman,~M.} and \textsc{Yampolsky,~M.},
		Non-computable {J}ulia sets.
		\textit{J.\ Amer.\ Math.\ Soc.} \textbf{19} (2006), 551--578.
		
		\bibitem[BY09]{BY09}
		\textsc{Braverman,~M.} and \textsc{Yampolsky,~M.},
		\textit{Computability of {J}ulia Sets},
		vol.~23 in \textit{Algorithms and Computation in Mathematics},
		Springer, Berlin, 2009.
		
		\bibitem[GPV07]{GirelaPelaezVukotic2007}
		\textsc{Girela,~D.}, \textsc{Pel\'aez,~J.\'A.}, and \textsc{Vukoti\'c,~D.},
		Integrability of the derivative of a {B}laschke product.
		\textit{Proc.\ Edinb.\ Math.\ Soc.\ (2)} \textbf{50} (2007), 673--687.
		
		\bibitem[GO08]{GAOI08}
		\textsc{Goldberg,~A.A.} and \textsc{Ostrovskii,~I.V.},
		\textit{Value Distribution of Meromorphic Functions},
		vol.~236 in \textit{Translations of Mathematical Monographs},
		Amer.\ Math.\ Soc., Providence, RI, 2008.
		Translated from the 1970 Russian original by M.~Ostrovskii,
		with an appendix by A.~Eremenko and J.K.~Langley.
		
		\bibitem[Ha64]{Ha64}
		\textsc{Hayman,~W.K.},
		\textit{Meromorphic Functions},
		Clarendon Press, Oxford, 1964.
		
		\bibitem[HW14]{HeittokangasWen2014}
		\textsc{Heittokangas,~J.} and \textsc{Wen},~Zhitao,
		Functions of finite logarithmic order in the unit disc, {P}art {I}.
		\textit{J.\ Math.\ Anal.\ Appl.} \textbf{415} (2014), 435--461.
		
		\bibitem[KMRZ15]{KawamuraMullerRosnickZiegler2015}
		\textsc{Kawamura,~A.}, \textsc{M\"uller,~N.Th.},
		\textsc{R\"osnick,~C.}, and \textsc{Ziegler,~M.},
		Computational benefit of smoothness: Parameterized bit-complexity
		of numerical operators on analytic functions and {G}evrey's hierarchy.
		\textit{J.\ Complexity} \textbf{31} (2015), 689--714.
		
		\bibitem[Le96]{Levin1996}
		\textsc{Levin,~B.Ya.},
		\textit{Lectures on Entire Functions},
		vol.~150 in \textit{Translations of Mathematical Monographs},
		Amer.\ Math.\ Soc., Providence, RI, 1996.
		
		\bibitem[MM08]{MCN08}
		\textsc{Matheson,~A.} and \textsc{McNicholl,~T.H.},
		Computable analysis and {B}laschke products.
		\textit{Proc.\ Amer.\ Math.\ Soc.} \textbf{136} (2008), 321--332.
		
		\bibitem[McN08]{McNichollInner2008}
		\textsc{McNicholl,~T.H.},
		Uniformly computable aspects of inner functions: Estimation and factorization.
		\textit{MLQ Math.\ Log.\ Q.} \textbf{54} (2008), 508--518.
		
		\bibitem[Ne25]{Nevanlinna1925}
		\textsc{Nevanlinna,~R.},
		Zur Theorie der meromorphen Funktionen.
		\textit{Acta Math.} \textbf{46} (1925), 1--99.
		
		\bibitem[PS18]{PaulySteinberg2018}
		\textsc{Pauly,~A.} and \textsc{Steinberg,~F.},
		Comparing representations for function spaces in computable analysis.
		\textit{Theory Comput.\ Syst.} \textbf{62} (2018), 557--582.
		
		\bibitem[PEC75]{PMC75}
		\textsc{Pour-El,~M.B.} and \textsc{Caldwell,~J.},
		On a simple definition of computable function of a real variable-with
		applications to functions of a complex variable.
		\textit{MLQ Math.\ Log.\ Q.} \textbf{21} (1975), 1--19.
		
		\bibitem[RY21]{RojasYampolsky2021}
		\textsc{Rojas,~C.} and \textsc{Yampolsky,~M.},
		Real quadratic {J}ulia sets can have arbitrarily high complexity.
		\textit{Found.\ Comput.\ Math.} \textbf{21} (2021), 59--69.
		
		\bibitem[Sp49]{Specker49}
		\textsc{Specker,~E.},
		Nicht konstruktiv beweisbare {S}\"atze der {A}nalysis.
		\textit{J.\ Symb.\ Log.} \textbf{14} (1949), 145--158.
		
		\bibitem[Tur37]{Tur37}
		\textsc{Turing,~A.M.},
		On computable numbers, with an application to the Entscheidungsproblem.
		\textit{Proc.\ Lond.\ Math.\ Soc.\ (2)} \textbf{42} (1937), 230--265.
		
		\bibitem[We00]{Wei00}
		\textsc{Weihrauch,~K.},
		\textit{Computable Analysis: An Introduction},
		in \textit{Texts in Theoretical Computer Science. An EATCS Series},
		Springer, Berlin, 2000.
		
		\bibitem[YS25]{YS25}
		\textsc{Yampolsky,~M.} and \textsc{Shevchenko,~I.O.},
		Computability of Brjuno-like functions.
		To appear in \textit{Canad.\ J.\ Math.}, 2025.
		DOI:10.4153/S0008414X2510179X
		
	\end{thebibliography}
\end{document}